\documentclass[final,3p,10pt,numbers]{elsarticle}
\journal{Journal of Geometry and Physics}
\ifdefined\myfooter
\myfooter[C]{Manuscript for Journal of Geometry and Physics}
\fi
\usepackage[T1]{fontenc}
\usepackage{lmodern}
\usepackage[utf8]{inputenc}
\usepackage[english]{babel}
\usepackage{amsmath,amssymb,amsthm,mathtools}
\usepackage[hidelinks]{hyperref}
\usepackage[expansion=false]{microtype}
\newcommand{\Der}{\operatorname{Der}}
\newcommand{\G}{{\mathfrak{g}}}
\newcommand{\h}{{\mathfrak{h}}}
\newcommand{\ad}{\mathrm{ad}}
\newcommand{\R}{\mathbb{R}}
\newcommand{\Id}{\operatorname{Id}}
\providecommand{\C}{\mathbb{C}}
\newtheorem{theorem}{Theorem}[section]
\newtheorem{pro}[theorem]{Proposition}
\newtheorem{Lem}[theorem]{Lemma}
\newtheorem{corollary}[theorem]{Corollary}
\theoremstyle{definition}
\newtheorem{Def}[theorem]{Definition}
\newtheorem{example}[theorem]{Example}
\theoremstyle{remark}
\newtheorem{remark}[theorem]{Remark}
\newcommand{\spn}{\operatorname{span}}
\newcommand{\orthsum}{\mathbin{\overset{\perp}{\oplus}}}
\newcommand{\m}{\mathfrak m}
\newcommand{\base}{{\mathfrak b}}
\newcommand{\cyc}{\mathop{\mathfrak S}\limits_{x,y,z}}
\numberwithin{equation}{section}
\allowdisplaybreaks
\hypersetup{pdftitle={Symplectic Reductive Homogeneous Spaces of Malcev Type},
	pdfauthor={T. A\"it Aissa, S. El Bourkadi and M. W. Mansouri}}

\begin{document}
	\begin{frontmatter}
		
		\title{Symplectic Reductive Homogeneous Spaces of Malcev Type}
		
		\author{T. A\"it Aissa}
		\ead{tarik.aitaissa@uit.ac.ma}
		
		\author{S. El Bourkadi}
		\ead{said.elbourkadi@uit.ac.ma}
		
		\author{M. W. Mansouri\corref{cor1}}
		\ead{mansourimohammed.wadia@uit.ac.ma}
		
		\cortext[cor1]{Corresponding author.}
		\affiliation{organization={Analysis, Geometry and Applications Laboratory (LAGA), Department of Mathematics, Faculty of Sciences, Ibn Tofail University},
			city={Kenitra},
			country={Morocco}}
		
		\begin{abstract}
			We study invariant symplectic forms on reductive homogeneous spaces
			whose tangent operations come from a Malcev algebra. We express
			the Jacobiator in terms of the symplectic form and show that the
			tangent bracket is Lie precisely when the derived algebra is isotropic.
			The tangent algebra is solvable, and its standard realization admits
			an invariant Lagrangian foliation. Up to isomorphism, exactly one six-dimensional real non-Lie Malcev algebra admits such a form.
			It is nilpotent, and its automorphism group has exactly two orbits
			on the set of homogeneous symplectic forms. For non-Lie central double extensions of abelian symplectic algebras, we characterize all invariant flat
			torsion-free symplectic connections on the standard realization.
			Every such connection is geodesically complete. We construct one when the
			square of the extension operator has rank at most one.
			For every homogeneous symplectic Malcev algebra, the standard realization $G_D/H_D$ is contractible and its symplectic
			form is exact, but no invariant primitive exists when
			$\dim(G_D/H_D)>0$. We compute the second relative cohomology of the
			two six-dimensional models. Finally, any connected symplectic
			reductive homogeneous space of Malcev type with connected transitive
			group and finite symplectic volume is a symplectic torus.
		\end{abstract}
		
		
	\end{frontmatter}
	
	\section{Introduction}
	Identify the tangent space at the origin of a reductive homogeneous space with a complement $\m$ of the isotropy algebra $\h$ in $\G$. The Lie bracket of two elements of $\m$ has two components. Its projection onto $\m$ enters the formula for the exterior derivative of an
	invariant form. Its isotropy component acts on the tangent space
	and enters the curvature of the canonical connection. Write $[x,y]$ for the projected product, $L_xy=[x,y]$ and
	$\rho$ for the infinitesimal isotropy representation. We call the
	presentation \emph{of Malcev type} if the projected product is a
	Malcev bracket and
	\[
	\rho([x,y]_{\h})=D(x,y),\qquad
	D(x,y)=[L_x,L_y]+L_{[x,y]}
	\quad\text{for all }x,y\in\m.
	\]
	
	There are two natural geometric questions about such a product.
	Which Malcev algebras occur as tangent algebras of symplectic
	homogeneous spaces of this type? When does the resulting space
	admit a complete invariant flat symplectic connection? The classical
	integration of Malcev algebras leads to analytic Moufang loops~\cite{Nagy}. Here we work with the reductive quotient of the
	standard enveloping Lie group. This construction keeps the
	isotropy action visible throughout the argument.
	
	For a symplectic Lie group, closedness of the left-invariant form
	amounts to a cyclic identity on the Lie algebra~\cite{BC,Chu}.
	Ren and Zhang~\cite[Proposition~4.4]{RZ} use this identity on a
	Malcev algebra to construct the compatible pre-Malcev product $P$
	defined by $\omega(P_xy,z)=-\omega(y,[x,z])$. For an invariant
	form on a reductive quotient, the isotropy must also preserve
	$\omega$. In a presentation of Malcev type this requires every
	$D(x,y)$ to be infinitesimally symplectic. We show that, under the
	cyclic identity, this additional condition is equivalent to the
	following formula for the Jacobiator.
	\[
	\omega(J(x,y,z),t)=\cyc\omega([x,y],[z,t]).
	\]
	It follows that the tangent bracket is Lie precisely when the
	derived algebra is isotropic. More generally, for any alternating form $\eta$
	satisfying the cyclic identity \eqref{cl} and isotropy
	condition \eqref{inv}, one has $\eta(\mathfrak s,\m)=0$
	for every semisimple subalgebra $\mathfrak s$, even if $\eta$ is
	degenerate. This forces solvability in the symplectic case and
	ensures that the standard realization is global.
	
	\smallskip
	\noindent\textbf{Main results.}
	Three consequences of this identity guide the paper.
	\begin{itemize}
		\item Theorems~\ref{sol} and~\ref{thgen}
		give solvability and a sequence of symplectic reductions to zero.
		The resulting Lagrangian subalgebra is stable under the inner
		derivations. It defines an invariant foliation on the standard
		realization, where these derivations generate the isotropy algebra.
		\item The smallest non-Lie examples occur in dimension six.
		A spectral argument forces nilpotence. Reduction by the Jacobian
		line then yields an abelian four-dimensional base. Reversing this
		reduction recovers the algebra $M_2^{-1}$ listed in~\cite[Table~6.1 of the preprint]{KPV} and yields
		exactly two real symplectic orbits (Theorem~\ref{thm:six}).
		Closedness determines the central term of the double extension,
		whereas the quadratic construction in~\cite{AB} uses an invariant
		symmetric form.
		\item For non-Lie double extensions of an abelian base,
		Theorem~\ref{gen} gives necessary and sufficient equations
		for invariant flat torsion-free symplectic connections on the standard
		realization. Every solution is complete
		(Theorem~\ref{glo}). Theorems~\ref{flt}
		and~\ref{r1} give solutions when $\operatorname{rank}A^2\le1$.
	\end{itemize}
	
	Abouqateb and Dani~\cite[Theorem~1.1]{AD} study a two-parameter family of invariant
	connections on symplectic reductive homogeneous spaces. In our
	setting the product $P$ of Ren and Zhang is the Nomizu map of
	the connection $\nabla^{0,1}$ in this family. Theorem~\ref{0th}
	separates two obstructions. The product $P$ is left-symmetric
	precisely when the Jacobiator vanishes, whereas $\nabla^{0,1}$
	is flat precisely when $[\m,[\m,\m]]=0$. In
	Example~\ref{fltfami} no member of the family is both flat
	and torsion-free. On the same space the double extension produces
	a complete flat torsion-free connection preserving the symplectic
	form (Example~\ref{fltn}).
	
	Two global questions remain even when the standard realization is
	contractible. The first concerns invariant primitives, studied by
	Abouqateb, Boucetta, Dani and Mansouri~\cite{ABDM}. We show that
	the differential of every invariant one-form annihilates the
	derived algebra in either argument (Theorem~\ref{thm:primitive}).
	This gives a rank bound even for non-unimodular transitive groups.
	For each six-dimensional model the invariant symplectic form
	represents a nonzero class in a seven-dimensional second relative
	cohomology group, although its de Rham class vanishes.
	
	The second question concerns arbitrary global presentations of
	Malcev type. For a compact space with almost effective action and
	flat $\nabla^{0,1}$, Abouqateb and Dani~\cite[Theorem~1.2(4)]{AD}
	obtain a symplectic torus. Within the class of Malcev presentations,
	Theorem~\ref{fini} derives the torus conclusion from finite
	symplectic volume alone, without assuming flatness or almost
	effectiveness. In fact the full Lie bracket of the chosen
	complement vanishes.
	
	\smallskip
	\noindent\textbf{Organization of the paper.}
	Section~\ref{Spre} derives the Jacobiator identity.
	Sections~\ref{Sred} and~\ref{sec:double} develop symplectic
	reduction and central double extensions. Section~\ref{Sob}
	proves solvability, establishes global existence and classifies the
	six-dimensional non-Lie pairs. Section~\ref{Sconn} studies
	the connections associated with the tangent product, and
	Section~\ref{Sr1} constructs flat symplectic connections on
	double extensions with abelian base. Section~\ref{Sglb}
	relates coadjoint orbits to the question of invariant primitives,
	computes relative cohomology in dimension six and concludes with
	a rigidity theorem for finite symplectic volume.
	
	\section{Invariant symplectic forms and Malcev algebras}\label{Spre}
	
	A pair $(G/H,\Omega)$ is called a
	\emph{symplectic reductive homogeneous space} if $G/H$ is a reductive
	homogeneous space and $\Omega$ is a $G$-invariant symplectic form on $G/H$.
	We first recall how to recognize such a form from its value at the origin.
	
	Let $G$ be a connected Lie group, $H$ a closed subgroup and $o=eH$. Fix a reductive decomposition
	\[
	\G=\h\oplus\m,\qquad \operatorname{Ad}(H)\m=\m,
	\]
	where $\G$ and $\h$ are the Lie algebras of $G$ and $H$, respectively. We identify $\m$ with $T_o(G/H)$ and write $\rho(a)x=[a,x]_{\G}$ for $a\in\h$ and $x\in\m$.
	We write $[x,y]_{\m}$ and $[x,y]_{\h}$ for the components of $[x,y]_{\G}$
	and use $\cyc$ for cyclic summation over $x,y,z$. All Lie groups and
	algebras considered below are finite-dimensional and real unless otherwise stated.
	
	Let $\omega\in\Lambda^2\m^*$ be nondegenerate. To extend $\omega$ to a
	$G$-invariant two-form, we must set
	\[
	\Omega_{gH}\big((d\ell_g)_o x,(d\ell_g)_o y\big)=\omega(x,y),
	\]
	where $\ell_g$ denotes the action of $g$ on $G/H$. Replacing $g$ by $gh$
	shows that this prescription is independent of the representative of $gH$
	precisely when
	\begin{equation}\label{H}
		\omega(\operatorname{Ad}(h)x,\operatorname{Ad}(h)y)=\omega(x,y)
		\qquad \forall h\in H.
	\end{equation}
	It remains to decide when $\Omega$ is closed. If $\pi:G\to G/H$ is the
	quotient map, then $\pi^*\Omega$ is left-invariant and its value at the
	identity vanishes whenever one argument lies in $\h$. Evaluating
	$d(\pi^*\Omega)$ on $x,y,z\in\m$ gives
	\[
	(d\Omega)_o(x,y,z)=-\cyc\omega([x,y]_{\m},z).
	\]
	Since $d\Omega$ is invariant, closedness is equivalent to
	\begin{equation}\label{clG}
		\cyc\omega([x,y]_{\m},z)=0.
	\end{equation}
	Thus \eqref{H} and \eqref{clG} recover the criterion recalled
	in~\cite[Section~2, Eqs.~(2.1)--(2.2)]{AD} (see also~\cite{Chu}).
	
	The closure condition involves only the projected bracket on $\m$.
	In contrast, \eqref{H} involves the action of $H$. When $H$ is connected,
	we can express this action infinitesimally by differentiating \eqref{H}.
	The resulting equivalent condition is
	\begin{equation}\label{inf}
		\omega(\rho(a)z,t)+\omega(z,\rho(a)t)=0
		\qquad(a\in\h,\ z,t\in\m).
	\end{equation}
	This raises a natural question. When can we read both conditions directly
	from the projected bracket?
	
	To see how the isotropy enters the bracket, consider the two
	Lie--Yamaguti operations on $\m$,
	\begin{equation}\label{LY}
		[x,y]=[x,y]_{\m},\qquad
		\{x,y,z\}=\rho([x,y]_{\h})z.
	\end{equation}
	The Jacobi identity in $\G$ gives
	$\cyc([[x,y],z]+\{x,y,z\})=0$.
	In particular, the projected bracket need not satisfy the Jacobi identity.
	We require the projected bracket to satisfy the Malcev identity
	\eqref{malcev} and the ternary operation to be given by
	$\{x,y,z\}=D(x,y)z$, with $D$ as in \eqref{D}.
	
	\begin{Def}
		A \emph{Malcev algebra} is a vector space $\m$ endowed with a skew-symmetric bilinear product $[\, ,\,]$ satisfying
		\begin{equation}\label{malcev}
			J(x,y,[x,z])=[J(x,y,z),x],\qquad
			J(x,y,z)=\cyc [[x,y],z].
		\end{equation}
		The alternating map $J$ is called the Jacobiator.
	\end{Def}
	
	For background on Malcev algebras, we refer to Sagle~\cite{Sagle} and
	Kuzmin~\cite{Kuzmin}. We recall the notation needed to describe the
	isotropy action and, later, to pass to subalgebras and quotients.
	
	For subspaces $U,V\subseteq\m$, let $[U,V]$ denote the span of the
	brackets $[u,v]$ with $u\in U$ and $v\in V$. A subspace $U$ is a
	\emph{subalgebra} if $[U,U]\subseteq U$, and is \emph{abelian} if
	$[U,U]=0$. A subspace $I$ is an \emph{ideal} if $[\m,I]\subseteq I$.
	In this case the product $[x+I,y+I]=[x,y]+I$ makes $\m/I$ a Malcev
	algebra, since \eqref{malcev} passes to the quotient.
	
	A \emph{derivation} of $\m$ is an endomorphism $A$ satisfying
	\[
	A[x,y]=[Ax,y]+[x,Ay]\qquad \forall x,y\in\m.
	\]
	The derivations form a Lie algebra $\Der(\m)$ under the commutator.
	For $x\in\m$, let $L_xy=[x,y]$. The inner derivations associated with pairs of elements are given by
	\begin{equation}\label{D}
		D(x,y)=[L_x,L_y]+L_{[x,y]},\qquad
		D(x,y)z=2[[x,y],z]-J(x,y,z).
	\end{equation}
	The fact that $D(x,y)$ is a derivation is a classical consequence of the Malcev identity (see~\cite[Eq.~(13)]{Kuzmin} and~\cite{Davenport}). For any $A\in\Der(\m)$, the identity $[A,L_x]=L_{Ax}$ yields
	\begin{equation}\label{equiv}
		[A,D(x,y)]=D(Ax,y)+D(x,Ay).
	\end{equation}
	Thus $\h_D=\spn\{D(x,y):x,y\in\m\}$ is a Lie subalgebra of $\Der(\m)$.
	
	Every ideal of $\m$ is stable under each $L_x$ and hence under $\h_D$.
	This observation will allow us to track the isotropy action through
	symplectic reduction.
	
	\begin{Def}
		We say that $G/H$, with its chosen reductive decomposition, is \emph{of Malcev type} if $[\, ,\,]$ in \eqref{LY} is a Malcev product and
		\begin{equation}\label{type}
			\rho([x,y]_{\h})=D(x,y)\qquad\text{for all }x,y\in\m.
		\end{equation}
		A \emph{symplectic reductive homogeneous space of Malcev type} is such a space endowed with a $G$-invariant symplectic form.
	\end{Def}
	
	Suppose now that $G/H$ is of Malcev type. In \eqref{inf} we may set
	$a=[x,y]_{\h}$. This gives a condition on $\omega$ involving only the
	operators $L_x$. To recover all of \eqref{inf} in this way, it suffices
	that the operators $\rho([x,y]_{\h})$ span the infinitesimal isotropy.
	
	\begin{pro}\label{prG}
		Let $G/H$ be of Malcev type. The value at $o$ of every $G$-invariant
		symplectic form is a nondegenerate alternating form satisfying
		\begin{align}
			\cyc\omega([x,y],z)&=0,\label{cl}\\
			\omega(D(x,y)z,t)+\omega(z,D(x,y)t)&=0.\label{inv}
		\end{align}
		Conversely, if $H$ is connected and $\rho(\h)=\h_D$, every such form
		extends uniquely to a $G$-invariant symplectic form on $G/H$.
	\end{pro}
	\begin{proof}
		Equation~\eqref{cl} is \eqref{clG}, and \eqref{inv}
		follows from \eqref{inf} and \eqref{type}. Conversely, if
		$\rho(\h)=\h_D$, linearity extends \eqref{inv} to all of
		\eqref{inf}. Connectedness of $H$ then gives \eqref{H}, and the
		construction at the beginning of the section proves the assertion.
	\end{proof}
	
	For a larger isotropy algebra or a disconnected isotropy group, one must
	still check \eqref{H} for the full action. For the standard realization of a
	homogeneous symplectic Malcev algebra, the subgroup $H_D$ is connected
	by definition and $\rho(\h_D)=\h_D$ by the enveloping bracket
	\eqref{env}. Theorem~\ref{thm:global} proves closedness of $H_D$.
	
	Neither \eqref{cl} nor \eqref{inv} refers to a choice of
	Lie group or reductive complement once the Malcev product is given.
	We therefore take these two identities as the starting point for the
	algebraic study.
	
	\begin{Def}
		A \emph{homogeneous symplectic structure} on a Malcev algebra $\m$ is a
		nondegenerate alternating form $\omega$ on $\m$ satisfying
		\eqref{cl} and \eqref{inv}. We call $(\m,\omega)$ a
		\emph{homogeneous symplectic Malcev algebra}.
	\end{Def}
	
	A derivation $A$ is called \emph{symplectic} if
	$\omega(Ax,y)+\omega(x,Ay)=0$ for all $x,y\in\m$. Thus
	\eqref{inv} says that $\h_D$ consists of symplectic derivations.
	
	We now eliminate the inner derivations from \eqref{inv}. The resulting identity determines the Jacobiator through pairings of brackets.
	
	\begin{theorem}\label{tJc}
		Let $\omega$ be a nondegenerate alternating form on a Malcev algebra $\m$ satisfying \eqref{cl}. Then $\omega$ is homogeneous symplectic if and only if
		\begin{equation}\label{Jc}
			\omega(J(x,y,z),t)=\cyc\omega([x,y],[z,t])
		\end{equation}
		for all $x,y,z,t\in\m$.
	\end{theorem}
	\begin{proof}
		By \eqref{cl},
		\[
		\omega([a,z],t)+\omega(z,[a,t])=\omega(a,[z,t]).
		\]
		Setting $a=[x,y]$ and using \eqref{D}, we see that \eqref{inv} is equivalent to
		\begin{equation}\label{polar}
			F(x,y,z,t)-F(x,y,t,z)=2\omega([x,y],[z,t]),
		\end{equation}
		where $F(x,y,z,t)=\omega(J(x,y,z),t)$. Let $\Psi$ denote the right-hand side of \eqref{Jc}. By skew-symmetry of $\omega$,
		\[
		\Psi(x,y,z,t)-\Psi(x,y,t,z)=2\omega([x,y],[z,t]).
		\]
		Thus $F=\Psi$ implies \eqref{polar}. Conversely, if \eqref{polar} holds, $S=F-\Psi$ is alternating in its first three arguments and symmetric in its last two. Hence
		\begin{align*}
			S(x,y,z,t)&=S(x,y,t,z)=-S(x,t,y,z)=-S(x,t,z,y)\\
			&=S(x,z,t,y)=S(x,z,y,t)=-S(x,y,z,t).
		\end{align*}
		Thus $2S=0$, and $S=0$ since the ground field has characteristic zero.
	\end{proof}
	
	To interpret \eqref{Jc}, consider the two ideals
	\[
	\m'=[\m,\m],\qquad
	\mathcal J(\m)=\spn\{J(x,y,z):x,y,z\in\m\},
	\]
	called the \emph{derived algebra} and the \emph{Jacobian ideal},
	respectively. The inclusion $[\m,\m']\subseteq\m'$ is immediate.
	For the second, the identity~\cite[Eq.~(11)]{Kuzmin}
	\[
	2[w,J(x,y,z)]=\cyc J(w,x,[y,z])
	\]
	gives $[\m,\mathcal J(\m)]\subseteq\mathcal J(\m)$. For any ideal $I$, the Jacobiator of three cosets is the coset of their Jacobiator. Hence
	\[
	\m/I\text{ is a Lie algebra}\quad\Longleftrightarrow\quad
	\mathcal J(\m)\subseteq I.
	\]
	In particular, $\mathcal J(\m)$ is the smallest ideal with Lie quotient. We call $\m$ \emph{metabelian} if $[\m',\m']=0$.
	
	For $U\subseteq\m$ a subspace, write
	$U^\perp=U^{\perp_\omega}=\{x\in\m:\omega(x,U)=0\}$.
	We call $U$ \emph{isotropic} if $U\subseteq U^\perp$ and
	\emph{Lagrangian} if $U=U^\perp$. These terms apply in particular to
	subalgebras and ideals.
	
	\begin{corollary}\label{cor:lie}
		A homogeneous symplectic Malcev algebra $(\m,\omega)$ is a Lie algebra if and only if its derived algebra $\m'=[\m,\m]$ is isotropic. In that case $\m$ is metabelian and $\dim\m'\leq\frac12\dim\m$.
	\end{corollary}
	\begin{proof}
		If $J=0$, equation~\eqref{polar} gives $\omega(\m',\m')=0$. The converse follows from \eqref{Jc} and nondegeneracy. For $u,v\in\m'$ and $x\in\m$, closure gives
		$\omega([u,v],x)=-\omega([v,x],u)-\omega([x,u],v)=0$.
		Thus $[\m',\m']=0$. The dimension bound follows from isotropy.
	\end{proof}
	
	\begin{remark}
		Condition \eqref{type} concerns the chosen complement. For instance, when the binary product is a Lie bracket, \eqref{D} gives $D(x,y)=2L_{[x,y]}$. The presentation of a Lie group with trivial isotropy therefore satisfies \eqref{type} precisely when $[[\m,\m],\m]=0$.
	\end{remark}
	
	The next example shows that a metabelian Malcev algebra can have a
	nonzero Jacobiator even when its lower central series is very short.
	We specify our convention for nilpotence, since products in a Malcev
	algebra depend on the placement of brackets.
	
	The \emph{center} of $\m$ is $Z(\m)=\{z\in\m:[z,\m]=0\}$. An ideal
	contained in $Z(\m)$ is called \emph{central}. We use the lower central
	series
	\begin{equation}\label{lower}
		\m^1=\m,\qquad \m^{k+1}=[\m,\m^k]\quad(k\geq1).
	\end{equation}
	It is descending, so each term is an ideal. We call $\m$ \emph{nilpotent}
	if $\m^s=0$ for some $s$. A nonzero nilpotent algebra has \emph{class}
	$c$ if $\m^c\ne0$ and $\m^{c+1}=0$. Then $\m^c\subseteq Z(\m)$.
	Both the center and each term of \eqref{lower} are preserved by
	every derivation, as follows directly from the derivation rule.
	
	The third power has a geometric interpretation. With
	$\h_D\m=\spn\{Az:A\in\h_D,\ z\in\m\}$, we have
	\begin{equation}\label{thirdpower}
		\h_D\m=\m^3.
	\end{equation}
	Both $[[x,y],z]$ and every term of $J(x,y,z)$ belong to $\m^3$.
	Thus \eqref{D} gives $\h_D\m\subseteq\m^3$. Conversely,
	$\cyc D(x,y)z=-J(x,y,z)$ puts every Jacobiator in $\h_D\m$.
	Since $2[[x,y],z]=D(x,y)z+J(x,y,z)$, this space contains the
	generators of $\m^3$.
	
	\begin{example}\label{ex:six}
		Consider the six-dimensional algebra with basis $e_1,\ldots,e_6$ and nonzero products, up to skew-symmetry,
		\[
		[e_1,e_2]=e_4,\quad [e_1,e_3]=e_5,\quad
		[e_2,e_5]=e_6,\quad [e_3,e_4]=-e_6.
		\]
		Here
		\[
		\m^2=\spn\{e_4,e_5,e_6\},\qquad
		\m^3=Z(\m)=\R e_6,\qquad \m^4=0.
		\]
		Thus the algebra is nilpotent of class three. Since $[\m^2,\m^2]=0$
		and $\m^3$ is central, both sides of \eqref{malcev} vanish. Yet $J(e_1,e_2,e_3)=2e_6$.
		
		Write $e^{ij}=e^i\wedge e^j$ in the dual basis and set
		$\omega=e^{16}+e^{23}+e^{45}$. This form is nondegenerate. The only potentially nonzero cyclic sums in \eqref{cl} occur on the triples $(e_1,e_2,e_5)$ and $(e_1,e_3,e_4)$, where they equal $1-1$ and $-1+1$, respectively. The only nonzero $D(e_i,e_j)$ with $i<j$ is
		\[
		D(e_2,e_3)x=-2e^1(x)e_6.
		\]
		Since $\omega(D(e_2,e_3)x,y)=2e^1(x)e^1(y)$ is symmetric, \eqref{inv} holds. Here $\omega|_{\m'}$ has rank two. The central line $I=\R e_6$ will also be useful for reduction.
		Indeed, $I^{\perp_\omega}=\spn\{e_2,e_3,e_4,e_5,e_6\}$ and
		$[I^{\perp_\omega},I^{\perp_\omega}]=I$, so the quotient
		$I^{\perp_\omega}/I$ is abelian.
	\end{example}
	
	For a geometric interpretation, let $\mathcal T^c$ and $R^c$ denote the torsion
	and curvature of the canonical reductive connection (zero Nomizu map).
	With our conventions, $\mathcal T^c(x,y)=-[x,y]$ and $R^c(x,y)=-D(x,y)$.
	Thus \eqref{D} gives
	\[
	R^c(x,y)z=-2\mathcal T^c(\mathcal T^c(x,y),z)+\cyc \mathcal T^c(\mathcal T^c(x,y),z).
	\]
	In particular the torsion determines the curvature. By
	Corollary~\ref{cor:lie}, the tangent product is Lie precisely when
	the image of $\mathcal T^c:\Lambda^2\m\to\m$ is isotropic. Equivalently, if
	$r=\tfrac12\operatorname{rank}(\omega|_{\m'})$, the non-Lie case
	is characterized by $r>0$. Example~\ref{ex:six} has $r=1$.
	
	Given a Malcev algebra $\m$, put $\G_D=\h_D\oplus\m$. The standard enveloping bracket is
	\begin{equation}\label{env}
		[A+x,B+y]_{\G_D}
		=[A,B]+D(x,y)+Ay-Bx+[x,y].
	\end{equation}
	For completeness, we verify the Jacobi identity. For triples containing an element of $\h_D$, it follows from the commutator identity, the derivation property and \eqref{equiv}. For $x,y,z\in\m$, the $\m$-component of the Jacobiator vanishes since
	$\cyc D(x,y)z=-J(x,y,z)$. For the $\h_D$-component, the Jacobi identity in $\operatorname{End}(\m)$ gives
	\[
	0=\cyc [[L_x,L_y],L_z]
	=\cyc\big(L_{D(x,y)z}-D([x,y],z)+L_{[[x,y],z]}\big).
	\]
	The first term sums to $-L_{J(x,y,z)}$ and the last to
	$L_{J(x,y,z)}$, by linearity of $u\mapsto L_u$. Hence $\cyc D([x,y],z)=0$.
	
	Let $G_D$ be the simply connected Lie group with Lie algebra
	$\G_D$ and $H_D$ the connected subgroup with Lie algebra $\h_D$.
	If $\m$ admits a homogeneous symplectic structure,
	Theorem~\ref{thm:global} guarantees that $H_D$ is closed.
	We call $G_D/H_D$ the \emph{standard realization} of $\m$.
	
	\begin{pro}\label{prc}
		Let $\omega$ be a nondegenerate alternating form on $\m$.
		Then $\omega$ is homogeneous symplectic if and only if the form
		\[
		\widetilde\omega(A+x,B+y)=\omega(x,y)
		\]
		is a Lie algebra $2$-cocycle on $\G_D$ with radical $\h_D$. For every $\m$
		admitting such a structure, evaluation at the origin gives a
		bijection between $G_D$-invariant symplectic forms on $G_D/H_D$
		and homogeneous symplectic structures on $\m$.
	\end{pro}
	\begin{proof}
		Since $\omega$ is nondegenerate, $\widetilde\omega(A+x,\cdot)=0$
		holds exactly when $x=0$. On three elements of $\m$, the cocycle condition is \eqref{cl}. On $A,x,y$, where $A\in\h_D$, it reads
		$\omega(Ax,y)+\omega(x,Ay)=0$.
		As $A$ ranges over the generators $D(u,v)$, this gives \eqref{inv}. All terms vanish on triples containing at least two elements of $\h_D$. For the last assertion, apply Proposition~\ref{prG}
		to the standard realization, where $H_D$ is connected and
		$\rho(\h_D)=\h_D$.
	\end{proof}
	
	\section{Symplectic reduction and invariant Lagrangian subalgebras}\label{Sred}
	
	In Example~\ref{ex:six}, passing from the central line $I$ to
	$I^{\perp_\omega}/I$ removes the Jacobiator. Two questions arise. Does
	the quotient always carry a homogeneous symplectic structure? Which
	part of the original isotropy still acts on it? The second question
	matters when we lift a Lagrangian subalgebra from the quotient. The
	isotropy inherited from the original algebra may be larger than the
	one generated by the reduced product.
	
	Throughout this section, $(\m,\omega)$ is a homogeneous symplectic
	Malcev algebra.
	
	Closure gives a useful relation between the center and the derived
	algebra. If $z\in Z(\m)$, then $\omega([x,y],z)=0$ for all $x,y\in\m$.
	Consequently,
	\begin{equation}\label{center}
		Z(\m)\subseteq(\m')^\perp,\qquad
		\dim Z(\m)\leq\dim\m-\dim\m'.
	\end{equation}
	In fact, $(\m')^\perp$ is abelian. For $u,v\in(\m')^\perp$, both terms
	on the right-hand side of
	\[
	\omega([u,v],x)=-\omega([v,x],u)-\omega([x,u],v)
	\]
	vanish for every $x\in\m$.
	
	\begin{Lem}\label{lem:orthideal}
		Let $I$ be an isotropic ideal of $\m$ and put $U=I^\perp$. Then $I$
		is abelian, $U$ is a subalgebra, and
		\begin{equation}\label{normal}
			U\text{ is an ideal of }\m\quad\Longleftrightarrow\quad [I,U]=0.
		\end{equation}
		In particular, if $I$ is central, then $\m'\subseteq U$.
	\end{Lem}
	\begin{proof}
		For $i,j\in I$ and $x\in\m$, both $[j,x]$ and $[x,i]$ lie in $I$.
		Closure and isotropy give $\omega([i,j],x)=0$, whence $[I,I]=0$.
		For $u\in U$, $i\in I$ and $x\in\m$, closure now gives
		\[
		\omega([u,x],i)=-\omega([i,u],x),
		\]
		since $[x,i]\in I$. Taking $x\in U$ shows that $[U,U]\subseteq U$.
		Allowing $x$ to vary over $\m$ proves \eqref{normal}. The last
		assertion follows from \eqref{center}.
	\end{proof}
	
	The preceding argument uses only closure. The invariance of $\omega$
	under the operators $D(x,y)$ places an additional restriction on the
	action of $U$ on $I$.
	
	\begin{pro}\label{prm}
		For every isotropic ideal $I$ and $U=I^\perp$, one has
		\begin{equation}
			D(I,\m)U=0,\qquad [[U,U],I]=0.
		\end{equation}
		More precisely, if $A_u i=[u,i]$ for $u\in U$ and $i\in I$, then
		\[
		A_uA_v+A_vA_u=0,\qquad J(i,u,v)=2A_vA_u i.
		\]
	\end{pro}
	\begin{proof}
		For $i\in I$ and $x\in\m$, the image of $D(i,x)$ lies in $I$, since
		each term in $D(i,x)y$ contains $i$. Thus, for $u\in U$ and $y\in\m$,
		\[
		\omega(D(i,x)u,y)=-\omega(u,D(i,x)y)=0.
		\]
		It follows that $D(i,x)u=0$. By \eqref{D} and alternation of $J$,
		\[
		2[[i,u],v]=J(i,u,v)=2[[v,i],u]\qquad(u,v\in U).
		\]
		The two outer brackets therefore account for the entire Jacobiator,
		so $[[u,v],i]=0$. Finally, $[[i,u],v]=A_vA_u i$ and
		$[[v,i],u]=-A_uA_v i$.
	\end{proof}
	
	\begin{corollary}
		If $I$ is a one-dimensional ideal, then $I^\perp$ is an ideal and
		$I\subseteq Z(I^\perp)$.
	\end{corollary}
	\begin{proof}
		Every line is isotropic. For $u\in I^\perp$, Proposition~\ref{prm}
		gives $A_u^2=0$. Since $I$ is one-dimensional, $A_u=0$.
		Apply Lemma~\ref{lem:orthideal}.
	\end{proof}
	
	We follow the symplectic reduction of Lie algebras studied by Baues
	and Cort\'es~\cite{BC}. In the present setting we must also keep track
	of the ternary operation and the Jacobian ideal.
	
	\begin{theorem}\label{thm:reduction}
		Let $I$ be an isotropic ideal, $U=I^\perp$ and $q:U\to\bar\m=U/I$
		the quotient map. The formulas
		\begin{equation}\label{red}
			[qu,qv]_{\bar\m}=q[u,v],\qquad
			\bar\omega(qu,qv)=\omega(u,v)
		\end{equation}
		define a homogeneous symplectic Malcev algebra of dimension
		$\dim\m-2\dim I$. Moreover,
		\begin{enumerate}
			\item Every element of $\h_D$ induces a symplectic derivation of
			$\bar\m$. If $\pi_I$ denotes the resulting representation, then
			$\h_{\bar D}$ is an ideal of $\pi_I(\h_D)$.
			\item The reduced algebra is a Lie algebra if and only if
			$\mathcal J(U)\subseteq I$, or equivalently if and only if
			$[U,U]$ is isotropic in $\m$.
		\end{enumerate}
	\end{theorem}
	
	\begin{proof}
		By Lemma~\ref{lem:orthideal}, $I$ is an ideal of the subalgebra $U$.
		The Malcev identity passes to the quotient. Since the radical of
		$\omega|_U$ is $U\cap U^\perp=I$, the second formula in \eqref{red}
		defines a nondegenerate alternating form. Its dimension follows from
		$\dim U=\dim\m-\dim I$. Closure follows by evaluating
		\eqref{cl} on lifts in $U$.
		
		Each $D(x,y)$ preserves $I$ because $I$ is an ideal. By
		\eqref{inv} it also preserves $U$. Thus
		$\pi_I(A)qu=q(Au)$ defines a representation of $\h_D$ by derivations
		preserving $\bar\omega$. In particular,
		\begin{equation}\label{inducedD}
			\bar D(qu,qv)=\pi_I(D(u,v))\qquad(u,v\in U).
		\end{equation}
		This proves the remaining invariance condition for $\bar\omega$.
		Applying \eqref{equiv} on $\bar\m$ to $\pi_I(A)$ shows that
		$[\pi_I(A),\h_{\bar D}]\subseteq\h_{\bar D}$.
		
		Finally, $\bar J(qu,qv,qw)=qJ(u,v,w)$, so
		$\mathcal J(\bar\m)=q(\mathcal J(U))$. The other criterion follows
		from Corollary~\ref{cor:lie} and
		$\bar\m'=q([U,U])$.
	\end{proof}
	
	\begin{remark}
		The distinction between $\mathcal J(U)$ and $\mathcal J(\m)$ is
		essential. In Example~\ref{ex:six}, take $I=\R e_2+\R e_4+\R e_6$.
		This is a Lagrangian ideal, so $U=I$ and $\mathcal J(U)=0$, whereas
		$\mathcal J(\m)=\R e_6$. Even for the central line $\R e_6$ in that
		example, the Jacobiator already vanishes on the orthogonal complement
		before taking the quotient.
	\end{remark}
	
	If $\m$ is nonzero and nilpotent, any line $I$ in the last nonzero
	term of \eqref{lower} is central. For such a line, Lemma~\ref{lem:orthideal} gives
	two exact sequences of Malcev algebras
	\begin{equation}\label{sequences}
		0\longrightarrow I\longrightarrow I^\perp\longrightarrow\bar\m
		\longrightarrow0,\qquad
		0\longrightarrow I^\perp\longrightarrow\m\longrightarrow\R
		\longrightarrow0.
	\end{equation}
	The first extension is central. Reversing these two steps is the
	starting point for a double extension.
	
	\begin{corollary}\label{cor:complete}
		Every nilpotent homogeneous symplectic Malcev algebra of dimension
		$2n$ reduces to zero by $n$ successive reductions by central lines.
	\end{corollary}
	\begin{proof}
		Subalgebras and quotients inherit nilpotence. At each nonzero stage
		Theorem~\ref{thm:reduction} applies to any central line and lowers
		the dimension by two.
	\end{proof}
	
	To obtain a Lagrangian subalgebra invariant under the
	original isotropy, we retain the induced action at every step of
	the reduction.
	
	\begin{theorem}\label{thm:lagrangian}
		Every nilpotent homogeneous symplectic Malcev algebra admits a
		Lagrangian subalgebra invariant under $\h_D$.
	\end{theorem}
	\begin{proof}
		Let $\mathfrak k$ be any Lie
		algebra of symplectic derivations of $\m$ such that every element of
		$\mathfrak k$ is nilpotent as an endomorphism. We claim that there
		exists a $\mathfrak k$-invariant Lagrangian subalgebra.
		
		We argue by induction on $\dim\m$. The claim is immediate for $\m=0$.
		The nonzero center of $\m$ is invariant under all derivations. By
		Engel's theorem applied to the action on $Z(\m)$, there exists a
		nonzero $f\in Z(\m)$ annihilated by $\mathfrak k$. Set $I=\R f$.
		Since $\mathfrak k$ preserves $\omega$, it preserves $I^\perp$ and
		acts on $I^\perp/I$ by nilpotent symplectic derivations. By induction,
		the reduced algebra admits a Lagrangian subalgebra
		$\bar{\mathfrak l}$ invariant under this induced action.
		Its inverse image $\mathfrak l=q^{-1}(\bar{\mathfrak l})$ is a
		$\mathfrak k$-invariant subalgebra. It is isotropic by \eqref{red}
		and has dimension $1+\frac12(\dim\m-2)=\frac12\dim\m$.
		
		To apply the claim to $\mathfrak k=\h_D$, observe that every $L_x$
		maps $\m^j$ into $\m^{j+1}$. By \eqref{D}, every linear combination
		of the $D(x,y)$ does so as well. Hence every element of $\h_D$ is
		nilpotent.
	\end{proof}
	
	\begin{example}
		In Example~\ref{ex:six}, reduction by $\R e_6$ gives an abelian
		symplectic algebra with basis $\bar e_2,\bar e_3,\bar e_4,\bar e_5$.
		The Lagrangian plane spanned by $\bar e_2,\bar e_4$ lifts to
		$\spn\{e_2,e_4,e_6\}$. In contrast, $\spn\{e_1,e_2,e_4\}$ is also a
		Lagrangian subalgebra, but $D(e_2,e_3)e_1=-2e_6$ lies outside it.
		Thus the invariance required to define a homogeneous distribution
		does impose a further condition.
	\end{example}
	
	\section{Symplectic double extensions of Malcev algebras}\label{sec:double}
	
	We now reconstruct the original algebra from the two exact sequences in \eqref{sequences}. Let $f$ be
	a nonzero central element of a homogeneous symplectic Malcev algebra
	$(\m,\omega)$. Choose $e\in\m$ with $\omega(e,f)=1$ and put
	$\base=(\R e\oplus\R f)^\perp$. The quotient map identifies $\base$ with the
	reduction $f^\perp/\R f$ as a symplectic vector space. We denote the
	transported product by $[\, ,\,]_\base$ and the restriction of $\omega$ by
	$\sigma$. The subspace $\base$ need not be a subalgebra of $\m$.
	
	Since $\m'\subseteq f^\perp=\base\oplus\R f$, there are unique maps
	$A\in\operatorname{End}(\base)$, $\alpha\in \base^*$ and
	$\beta\in\Lambda^2 \base^*$ such that
	\begin{equation}\label{doublebracket}
		[e,x]=Ax+\alpha(x)f,\qquad
		[x,y]=[x,y]_\base+\beta(x,y)f,\qquad [f,\m]=0
		\quad(x,y\in \base).
	\end{equation}
	Evaluating \eqref{cl} on $(e,x,y)$ gives
	$\sigma(Ax,y)-\beta(x,y)+\sigma(x,Ay)=0$. Thus the central component
	of $[x,y]$ is determined by $A$,
	\begin{equation}\label{betaA}
		\beta_A(x,y)=\sigma(Ax,y)+\sigma(x,Ay).
	\end{equation}
	Conversely, start with any homogeneous symplectic Malcev algebra
	$(\base,\sigma)$ and a pair $(A,\alpha)$. On
	$\m=\R e\oplus \base\oplus\R f$ take the product \eqref{doublebracket}
	with $\beta=\beta_A$ and the form
	\begin{equation}\label{doubleform}
		\omega|_{\base\times \base}=\sigma,\qquad \omega(e,f)=1,\qquad
		\omega(e,\base)=\omega(f,\base)=0.
	\end{equation}
	The form is nondegenerate and satisfies \eqref{cl}. We must
	decide when the product is Malcev and when its inner derivations
	preserve $\omega$.
	
	We first separate the Malcev identity on the quotient by $\R f$ from
	its central component. On $E=\R e\oplus \base$ define a skew product $p$
	and an alternating form $\theta$ by
	\[
	p(e,x)=Ax,\quad p(x,y)=[x,y]_\base,\qquad
	\theta(e,x)=\alpha(x),\quad \theta(x,y)=\beta_A(x,y).
	\]
	For $b=p$ or $b=\theta$, set
	\begin{equation}\label{sagletest}
		S_b(u,v,w,t)=
		\sum_{\mathrm{cyc}(u,v,w,t)} b\big(p(p(u,v),w),t\big)
		-b\big(p(u,w),p(v,t)\big),
	\end{equation}
	where the sum runs over the four cyclic rotations of the arguments.
	
	\begin{Lem}\label{lem:malcevtest}
		The product \eqref{doublebracket} is Malcev if and only if, for
		$x,y,z,t\in \base$,
		\begin{align}
			S_\theta(x,y,z,t)&=0,\label{centraltest}\\
			S_b(e,x,y,z)=S_b(e,e,x,y)=S_b(e,x,e,y)&=0
			\qquad (b=p,\theta).\label{mixedtest}
		\end{align}
	\end{Lem}
	\begin{proof}
		Over $\R$ the Malcev identity is equivalent to the multilinear
		identity of Sagle~\cite[Eq.~(10)]{Kuzmin},
		\[
		\sum_{\mathrm{cyc}(u,v,w,t)}[[[u,v],w],t]=[[u,w],[v,t]].
		\]
		As $f$ is central, the difference of the two sides on $E$ is exactly
		$S_p+S_\theta f$. On $\base^4$ the first component vanishes by hypothesis.
		A cyclic shift replaces $[[u,w],[v,t]]$ by $[[v,t],[w,u]]$,
		which is the same element. Thus both components are cyclically invariant. With two
		occurrences of $e$, the equal arguments are either adjacent or opposite
		in the cyclic order. With three or more occurrences all terms vanish.
		This exhausts the possibilities by multilinearity.
	\end{proof}
	
	There is a useful distinction between this test and the corresponding
	one for Lie algebras. The failure of $A$ to be a derivation is itself
	a component of the Jacobiator. To make this precise, put
	\begin{align*}
		\Delta_A(x,y)&=[Ax,y]_\base+[x,Ay]_\base-A[x,y]_\base,\\
		T_A(x,y,z)&=\cyc\beta_A([x,y]_\base,z),\\
		P_A(x,y)&=\sigma(A^2x,y)+\sigma(x,A^2y).
	\end{align*}
	We use $J_\base$ for the Jacobiator of $\base$. In the mixed triple the central coefficient is
	$\beta_A(Ax,y)+\beta_A(x,Ay)-\alpha([x,y]_\base)$, since any inner
	central term disappears in the outer bracket. Substituting
	\eqref{betaA} gives
	\begin{align}
		J(x,y,z)&=J_\base(x,y,z)+T_A(x,y,z)f,\label{jacbase}\\
		J(e,x,y)&=\Delta_A(x,y)+
		\big(P_A(x,y)+2\sigma(Ax,Ay)-\alpha([x,y]_\base)\big)f.
		\label{jacmixed}
	\end{align}
	
	\begin{theorem}\label{thm:double}
		Assume \eqref{centraltest} and \eqref{mixedtest}. The form
		\eqref{doubleform} defines a homogeneous symplectic structure on
		\eqref{doublebracket} if and only if, for all $x,y,z\in \base$,
		\begin{align}
			\cyc\sigma(A[x,y]_\base,z)&=0,\label{Hom1}\\
			\sigma(\Delta_A(x,y),z)&=\sigma(Ax,[y,z]_\base)+\sigma(Ay,[z,x]_\base)
			+\sigma([x,y]_\base,Az),\label{Hom2}\\
			\alpha([x,y]_\base)&=P_A(x,y).\label{Hom3}
		\end{align}
		Every homogeneous symplectic Malcev algebra with a nonzero central
		element arises in this way from its reduction by the corresponding
		central line.
	\end{theorem}
	\begin{proof}
		By Theorem~\ref{tJc} it suffices to test
		\eqref{Jc}. Both sides vanish if any argument is $f$,
		since the derived algebra lies in $f^\perp$. On $\base^4$ the identity
		reduces to the one on $\base$. Both sides are alternating in the first
		three arguments, so only three cases remain.
		
		On $(x,y,z,e)$, equation~\eqref{jacbase} and $\omega(f,e)=-1$
		give
		\[
		-T_A(x,y,z)=-\cyc\sigma([x,y]_\base,Az).
		\]
		Using \eqref{betaA} gives \eqref{Hom1}. On $(e,x,y,z)$
		the left-hand side is $\sigma(\Delta_A(x,y),z)$ and the three pairings
		on the right give \eqref{Hom2}. Finally, on $(e,x,y,e)$ the
		right-hand side is $-2\sigma(Ax,Ay)$. Comparison with
		\eqref{jacmixed} gives \eqref{Hom3}. Each step is reversible.
		
		For the last assertion choose $e$ and $\base$ as at the beginning of
		the section. Theorem~\ref{thm:reduction} supplies the homogeneous
		symplectic structure on $\base$, and closure forces \eqref{betaA}.
		The preceding tests then hold for the resulting pair.
	\end{proof}
	
	We call a pair satisfying \eqref{centraltest}, \eqref{mixedtest}
	and \eqref{Hom1}--\eqref{Hom3} \emph{admissible} and the
	resulting algebra a \emph{symplectic double extension} of $(\base,\sigma)$.
	For fixed $A$, equation~\eqref{Hom3} requires $P_A$, viewed
	as a functional on $\Lambda^2\base$, to vanish on the kernel of the
	bracket map $\Lambda^2\base\to \base$. If it does, this equation determines
	$\alpha$ on $\base'$. The Malcev identity further restricts its values
	on $A(\base')$.
	
	\begin{pro}
		If $(A,\alpha_0)$ is admissible, the set of all $\alpha$ for which
		$(A,\alpha)$ is admissible is the affine space
		\[
		\alpha_0+\operatorname{Ann}\big(\base'+A(\base')\big),
		\]
		where $\operatorname{Ann}(W)=\{\lambda\in \base^*:\lambda|_W=0\}$.
	\end{pro}
	\begin{proof}
		Write $\alpha=\alpha_0+\lambda$. By \eqref{Hom3} we must have
		$\lambda(\base')=0$. Only $S_\theta$ can change in the Malcev test.
		Since $p$ takes values in $\base$, the last term in \eqref{sagletest}
		is unchanged. In the cyclic sum only terms with last argument $e$
		can change. On $(e,x,y,z)$ the difference is
		$-\lambda([[x,y]_\base,z]_\base)=0$. On $(e,x,e,y)$ the two contributions
		involve brackets in $\base'$ and vanish. On $(e,e,x,y)$ the difference is
		\[
		-\lambda([Ax,y]_\base)+\lambda(A[x,y]_\base)=\lambda(A[x,y]_\base).
		\]
		This proves both inclusions.
	\end{proof}
	
	\begin{corollary}\label{cor:doubleLie}
		An admissible pair gives a Lie algebra if and only if $\base$ is a Lie
		algebra, $A(\base)$ is isotropic and $\sigma(A(\base),\base')=0$.
	\end{corollary}
	\begin{proof}
		The projection of $\m'$ onto $\base$ along $\R f$ in $f^\perp$ is
		$\base'+A(\base)$. Thus $\m'$ is isotropic exactly when $\base'+A(\base)$ is
		isotropic in $\base$. Apply Corollary~\ref{cor:lie} to both algebras.
	\end{proof}
	
	\begin{pro}\label{prop:niltest}
		For an admissible pair, put $U_1=\base$ and
		$U_{j+1}=A(U_j)+[\base,U_j]_\base$. The double extension is nilpotent if and
		only if $U_j=0$ for some $j$. Consequently, every nilpotent
		homogeneous symplectic Malcev algebra of dimension $2n$ is obtained
		from zero by $n$ successive symplectic double extensions satisfying
		this condition.
	\end{pro}
	\begin{proof}
		Under the quotient map $\m\to E=\m/\R f$, the image of $\m^2$
		is $A(\base)+\base'=U_2$. Inductively, the image of $\m^j$ is $U_j$ for
		all $j\geq2$. If $U_j=0$ then $\m^j\subseteq\R f$ and
		$\m^{j+1}=0$. The converse is immediate. For the last assertion
		reverse the reductions in Corollary~\ref{cor:complete} using
		Theorem~\ref{thm:double} at each step.
	\end{proof}
	
	On an abelian base the entire test reduces to two conditions on
	$A$. In particular, the central functional $\alpha$ is free.
	
	\begin{corollary}\label{cor:abelianbase}
		If $\base$ is abelian, the pair $(A,\alpha)$ is admissible if and only if
		\begin{equation}
			A^2\in\mathfrak{sp}(\base,\sigma),\qquad A^3=0.
		\end{equation}
		There is no restriction on $\alpha$. The extension is nilpotent of
		class at most four, and it is a Lie algebra precisely when $A(\base)$
		is isotropic.
	\end{corollary}
	\begin{proof}
		Since the base bracket vanishes, \eqref{Hom1} and \eqref{Hom2} hold automatically, and
		\eqref{Hom3} says $P_A=0$. Under this condition the only possibly
		nonzero Jacobiators on the summands of $\m$ are
		\[
		J(e,x,y)=2\sigma(Ax,Ay)f.
		\]
		They are central. Taking $(e,x,y)$ in \eqref{malcev} gives
		$0=J(e,x,Ay)=2\sigma(Ax,A^2y)=-2\sigma(A^3x,y)$.
		Conversely, $A^3=0$ and $P_A=0$ imply that $J$ vanishes whenever
		one argument lies in $A(\base)+\R f$, which contains $\m'$. Hence both
		sides of \eqref{malcev} vanish. Finally $U_4=A^3(\base)=0$ in
		Proposition~\ref{prop:niltest}, so $\m^5=0$. The Lie criterion
		follows from Corollary~\ref{cor:doubleLie}.
	\end{proof}
	
	For later use, observe that the projections of $\m^2$ and $\m^3$
	onto $\base$ are $A(\base)$ and $A^2(\base)$, respectively. Since
	$\sigma(A\base,A^2\base)=0$, one has $[\base,A^2\base]=0$. Consequently
	\begin{equation}\label{class4}
		\m^4=\alpha(A^2\base)f,\qquad \m^5=0.
	\end{equation}
	In particular, if $A^2\ne0$, the nilpotency class is three for
	$\alpha A^2=0$ and four otherwise.
	
	\begin{example}\label{ex:reconstruct}
		For the reduction in Example~\ref{ex:six}, take
		$\base=\spn\{e_2,e_3,e_4,e_5\}$ with zero product and
		$\sigma=e^{23}+e^{45}$. Set $\alpha=0$ and
		\[
		Ae_2=e_4,\qquad Ae_3=e_5,\qquad Ae_4=Ae_5=0.
		\]
		Here $A^2=0$ and $\sigma(Ae_2,Ae_3)=1$. The central term is
		$\beta_A=e^{25}-e^{34}$. Taking $e=e_1$ and $f=e_6$ recovers all
		four brackets and gives $J(e_1,e_2,e_3)=2e_6$.
	\end{example}
	
	\begin{example}
		The requirement that $A$ be a derivation would exclude even some
		presentations of an orthogonal direct sum. Take a non-Lie homogeneous
		symplectic Malcev algebra $(\base,\sigma)$ and choose $v\in \base$ with
		$J_\base(v,\cdot,\cdot)\ne0$. Adjoin a central symplectic plane with basis
		$e_0,f$ and $\omega(e_0,f)=1$. Replace $e_0$ by $e=e_0+v$ and
		identify the new orthogonal complement of $\R e\oplus\R f$ with $\base$
		by $s(x)=x-\sigma(v,x)f$. Then
		\begin{align*}
			[e,s(x)]&=s([v,x]_\base)+\sigma(v,[v,x]_\base)f,\\
			[s(x),s(y)]&=s([x,y]_\base)+\sigma(v,[x,y]_\base)f.
		\end{align*}
		Thus $A=L_v$ and $\alpha(x)=\sigma(v,[v,x]_\base)$. This pair is
		admissible by construction, yet $\Delta_A(x,y)=J_\base(v,x,y)$ is not
		identically zero. For instance, take $\base$ from Example~\ref{ex:six}
		and $v=e_1$. Then $\Delta_A(e_2,e_3)=2e_6$.
	\end{example}
	
	The reconstruction depends on the choice of a generator of the
	central line and on the complementary vector $e$. We record the
	precise effect of these choices. An isomorphism of extensions with
	a distinguished central line is a symplectic algebra isomorphism
	mapping the distinguished line onto the distinguished line.
	
	\begin{pro}\label{prop:marked}
		Let $(A,\alpha)$ and $(A',\alpha')$ be admissible data on $(\base,\sigma)$
		and $(\widehat \base,\sigma')$, respectively. The corresponding extensions are
		isomorphic with their distinguished central lines if and only if
		there are a symplectic algebra isomorphism $P:\widehat \base\to \base$, a scalar
		$a\ne0$ and $v\in \base$ such that
		\begin{align}
			PA'x&=(aA+L_v)Px,\label{markedA}\\
			\alpha'(x)&=a^2\alpha(Px)+a\beta_A(v,Px)+\sigma(v,PA'x)
			\qquad(x\in \widehat \base).\label{markedalpha}
		\end{align}
		Here $L_v$ is left multiplication in $\base$.
	\end{pro}
	\begin{proof}
		A symplectic map from the primed extension onto the unprimed one
		preserving the indicated lines has the form
		\[
		f'\mapsto a^{-1}f,\quad e'\mapsto ae+v+bf,\quad
		x\mapsto Px-a^{-1}\sigma(v,Px)f,
		\]
		where $b\in\R$ and $P$ is the induced symplectic map on the reductions.
		Indeed, pairing with the images of $f'$ and $e'$ determines the
		coefficients of $e$ and $f$ in the image of $x$. Preservation of
		$[e',x]$ gives exactly \eqref{markedA} and \eqref{markedalpha}.
		Preservation of $[x,y]$ in the quotient says that $P$ is an algebra
		isomorphism. The central component then follows from
		\[
		\beta_{A'}(x,y)=a\beta_A(Px,Py)+\sigma(v,[Px,Py]_\base),
		\]
		by \eqref{markedA} and closure of $\sigma$. Conversely these
		computations show that the displayed map preserves all products.
	\end{proof}
	
	For an abelian base, $PA'=aAP$. Since $A^3=0$ and $A^2$ is
	infinitesimally symplectic, $\sigma(Av,A^2z)=0$. Hence
	\begin{equation}
		\alpha'((A')^2x)=a^4\alpha(A^2Px).
	\end{equation}
	In particular, the vanishing of $\alpha$ on $A^2(\base)$ is independent
	of the splitting for a fixed central line. If the base is abelian and the extension is
	non-Lie, then $\mathcal J(\m)=\R f$ by \eqref{jacmixed}. Every
	algebra isomorphism preserves the Jacobian ideal, so in this case
	the criterion also classifies isomorphisms without a distinguished
	line.
	
	\section{Solvability, global realizations and classification in dimension six}\label{Sob}
	
	Can a nonzero semisimple Malcev algebra occur as a subalgebra of a
	homogeneous symplectic Malcev algebra? Restriction of the form to a
	subalgebra preserves \eqref{cl} and \eqref{inv}, but
	may destroy nondegeneracy. We therefore study the two identities for
	an arbitrary alternating form $\eta$, allowing a nonzero radical
	$\ker\eta=\{x:\eta(x,\m)=0\}$.
	
	\begin{pro}\label{prop:liesub}
		Let $\mathfrak a$ be a Lie subalgebra of a Malcev algebra $\m$ and
		let $\eta$ satisfy \eqref{cl} and \eqref{inv}. Then
		$\eta(\mathfrak a',\mathfrak a')=0$. Consequently, if $\eta$ is
		nondegenerate, every Lie subalgebra satisfies
		\[
		\dim\mathfrak a'\leq\tfrac12\dim\m.
		\]
		If, in addition, $\eta|_{\mathfrak a}$ is nondegenerate, then
		$\mathfrak a$ is metabelian.
	\end{pro}
	\begin{proof}
		Equation~\eqref{polar} follows from the two identities without
		using nondegeneracy. Applying it to four elements of $\mathfrak a$
		gives the first assertion since their Jacobiators vanish. The dimension
		bound follows from isotropy in $\m$. The last assertion follows by
		applying Corollary~\ref{cor:lie} to $\mathfrak a$.
	\end{proof}
	
	For a perfect Lie subalgebra this argument gives only
	$\eta(\mathfrak a,\mathfrak a)=0$. We need to control the pairings
	with the rest of $\m$. The following lemma is the key step.
	
	\begin{Lem}\label{lem:sl2}
		Let $\m$ be a complex Malcev algebra and let $\eta$ be a complex
		alternating bilinear form satisfying \eqref{cl} and
		\eqref{inv}. Every subalgebra
		$\mathfrak s\simeq\mathfrak{sl}_2(\C)$ of $\m$ lies in $\ker\eta$.
	\end{Lem}
	\begin{proof}
		Restrict the regular Malcev module of $\m$ to $\mathfrak s$.
		Since $\mathfrak s$ is semisimple and the ground field has
		characteristic zero, this module is completely reducible~\cite[Theorem~5.5, p.~129]{Kuzmin}. We use the following special
		case of Carlsson's classification~\cite{Carlsson}. Each irreducible
		summand $W$ is either a Lie module, in which case
		$[L_x,L_y]|_W=L_{[x,y]}|_W$ for $x,y\in\mathfrak s$, or a
		two-dimensional non-Lie module.
		
		For a precise statement of the exceptional case, see~\cite[Theorem~3 and the trichotomy following its proof]{ES}.
		Indeed, if $W$ is non-Lie, its annihilator contains no nonzero
		ideal of the simple algebra $\mathfrak s$, since the zero action
		would be a Lie action. Thus $W$ is almost faithful in the terminology
		of~\cite{ES}. Regard both $\mathfrak s$ and $W$ as purely even.
		The first case of the trichotomy requires a zero even part and
		the second a seven-dimensional simple non-Lie algebra over its
		centroid. Only the third case remains. For the split algebra
		$\mathfrak{sl}_2(\C)$ the module described immediately before~\cite[Theorem~3]{ES} has underlying space $\C^2$.
		See also~\cite[Example~2.1 and the discussion following
		Corollary~3.2 of the preprint]{Lopez}.
		
		Suppose first that $W$ is a Lie module. On both $\mathfrak s$ and $W$
		we have $D(x,y)=2L_{[x,y]}$ for $x,y\in\mathfrak s$. Since
		$[\mathfrak s,\mathfrak s]=\mathfrak s$, invariance gives
		\[
		\eta([a,b],w)+\eta(b,[a,w])=0
		\qquad(a,b\in\mathfrak s,\ w\in W).
		\]
		On the other hand, closure gives
		\[
		\eta([a,b],w)+\eta(b,[a,w])=\eta(a,[b,w]).
		\]
		Thus $\eta(\mathfrak s,[\mathfrak s,W])=0$. Substitution in the
		first equality yields $\eta([\mathfrak s,\mathfrak s],W)=0$.
		
		Suppose next that $\dim W=2$ and consider the map
		\[
		F:\mathfrak s\longrightarrow W^*,\qquad F(a)(w)=\eta(a,w).
		\]
		Its kernel is nonzero by dimension. For $a\in\ker F$ and
		$x,y\in\mathfrak s$, invariance gives
		\[
		\eta(D(x,y)a,w)=-\eta(a,D(x,y)w)=0,
		\]
		since $W$ is stable under $D(x,y)$. On $\mathfrak s$ the operators
		$D(x,y)$ span $\ad\mathfrak s$. Hence $\ker F$ is a nonzero ideal
		of $\mathfrak s$ and equals $\mathfrak s$. This proves
		$\eta(\mathfrak s,W)=0$ in both cases.
	\end{proof}
	
	Recall that a Malcev algebra is \emph{solvable} if the sequence
	$\m^{(0)}=\m$, $\m^{(j+1)}=[\m^{(j)},\m^{(j)}]$ terminates at zero.
	Its radical is its largest solvable ideal. A Malcev algebra is
	\emph{semisimple} if its radical is zero.
	
	\begin{theorem}\label{sol}
		Let $\m$ be a finite-dimensional real or complex Malcev algebra.
		Every semisimple subalgebra of $\m$ lies in the radical of every
		alternating form satisfying \eqref{cl} and \eqref{inv}.
		In particular, every homogeneous symplectic Malcev algebra is solvable.
	\end{theorem}
	\begin{proof}
		We first work over $\C$. A semisimple Malcev algebra is a direct sum
		of simple ideals. Each simple factor is either a simple Lie algebra
		or the seven-dimensional simple non-Lie Malcev algebra~\cite[Section~5.1]{KS}. A complex simple Lie algebra is spanned by its
		root $\mathfrak{sl}_2$-subalgebras, since they contain all root spaces
		and the simple coroots. For the non-Lie factor, write the split basis of~\cite[pp.~119--120]{Kuzmin} as $h,x_i,y_i$ $(1\le i\le3)$.
		Up to skew-symmetry the table is
		\[
		\begin{aligned}
			[h,x_i]&=-x_i,&[h,y_i]&=y_i,&[x_i,y_j]&=\tfrac12\delta_{ij}h,\\
			[x_i,x_j]&=y_k,&[y_i,y_j]&=x_k
		\end{aligned}
		\]
		where the second row uses cyclic permutations of $(1,2,3)$.
		For each $i$, the elements $H=-2h$, $E=2x_i$, $F=-2y_i$
		satisfy $[H,E]=2E$, $[H,F]=-2F$ and $[E,F]=H$.
		These three subalgebras span the factor. Lemma~\ref{lem:sl2} now gives
		the assertion for every semisimple subalgebra.
		
		For a real algebra, complexify both the product and the form.
		The complexification of a real semisimple Malcev algebra is
		semisimple by the nondegeneracy criterion for its Killing form~\cite[Section~5.1]{KS}. The complex result therefore gives the real
		one by restriction. Finally, the Levi decomposition in characteristic
		zero~\cite[Section~5.1]{KS} gives a semisimple subalgebra complementary
		to the radical of $\m$. Nondegeneracy of $\eta$ forces this complement
		to vanish.
	\end{proof}
	
	\begin{corollary}
		No nonzero semisimple Malcev algebra, and in particular no nonabelian
		simple Malcev algebra, admits a homogeneous symplectic structure.
		More generally, no such algebra occurs as a subalgebra or a quotient
		of a homogeneous symplectic Malcev algebra. The derived algebra of
		every homogeneous symplectic Malcev algebra is nilpotent.
	\end{corollary}
	\begin{proof}
		Solvability passes to subalgebras and quotients. The last assertion
		follows from~\cite[Corollary~2.8]{Kuzmin}.
	\end{proof}
	
	We record the form of triangularization needed both for the
	enveloping Lie algebra and for the classification below.
	
	\begin{Lem}\label{lem:triangular}
		Let $\mathfrak a$ be a finite-dimensional solvable Malcev algebra
		over $\C$. There is a complete flag invariant under every $L_x$.
		In a basis adapted to this flag, all $L_u$ with $u\in\mathfrak a'$
		and all $D(x,y)$ are strictly upper triangular.
	\end{Lem}
	\begin{proof}
		Choose a composition series of the regular module. Over $\C$ each
		factor is split and irreducible, hence one-dimensional by~\cite[Lemma~2.9]{Kuzmin}. This gives the flag. For a solvable
		algebra, elements of the derived algebra act nilpotently in the
		regular representation~\cite[Theorem~2.7 and the paragraph following
		Corollary~2.12]{Kuzmin}. Kuzmin uses right multiplications, which
		differ from ours by a sign. Thus $L_u$ has zero diagonal.
		The same holds for $[L_x,L_y]$, and the assertion for $D(x,y)$
		follows from \eqref{D}.
	\end{proof}
	
	Theorem~\ref{sol} concerns the tangent product. We now
	ask what it implies about the Lie group acting transitively. In the
	classical setting a connected semisimple group can act transitively
	on a symplectic manifold. For instance, its coadjoint orbits carry
	the Kirillov--Kostant--Souriau form. At the Lie algebra level the
	cocycle of an invariant symplectic form on a semisimple homogeneous
	space is a coboundary by Whitehead's lemma, so its kernel is a
	coadjoint stabilizer. For the relation with central extensions in
	the general case see Beckett and Figueroa-O'Farrill~\cite{BF}.
	The Malcev condition imposes a different restriction on the
	transitive action.
	
	\begin{theorem}\label{thm:global}
		Let $(G/H,\Omega)$ be a connected symplectic reductive homogeneous
		space of Malcev type, with $G$ connected. The ideal of $\G$ generated
		by $\m$ is solvable. In particular the radical of $G$ acts
		transitively. In positive dimension $G$ cannot be semisimple, and
		if $\G$ is reductive as a Lie algebra the tangent product is abelian.
		Moreover, for every homogeneous symplectic Malcev algebra the standard
		enveloping Lie algebra $\G_D$ is solvable and $H_D$ is closed in
		the simply connected group $G_D$.
	\end{theorem}
	\begin{proof}
		First consider the map
		\[
		\Phi:\G_D\longrightarrow\mathfrak{gl}(\m),\qquad
		\Phi(A+x)=A-L_x .
		\]
		It is a Lie homomorphism by \eqref{env},
		$[A,L_x]=L_{Ax}$ and $[L_x,L_y]=D(x,y)-L_{[x,y]}$.
		By Theorem~\ref{sol} and Lemma~\ref{lem:triangular}, the $L_x$ and hence also the $D(x,y)$
		are simultaneously triangular over $\C$. Thus the image is solvable.
		On the kernel the projection to $\m$ is injective, and the projection
		of $[L_x+x,L_y+y]_{\G_D}$ is $3[x,y]$. Its derived series therefore
		projects into the derived series of $\m$. This proves solvability of
		the kernel and of $\G_D$.
		
		In a general realization put
		$\h_0=\spn\{[x,y]_{\h}:x,y\in\m\}$ and
		$\mathfrak t=\h_0\oplus\m$.
		The Jacobi identity gives $[\h,\h_0]\subseteq\h_0$,
		so $\mathfrak t$ is the ideal generated by $\m$. By \eqref{type},
		\[
		\mathfrak t\longrightarrow\G_D,\qquad a+x\longmapsto\rho(a)+x
		\]
		is a surjective Lie homomorphism. Its kernel commutes with $\m$
		and therefore with the Lie algebra generated by $\m$. This is a
		central extension, so $\mathfrak t$ is solvable. Its connected
		subgroup has an open orbit through $o$ and is normal in $G$.
		All its orbits are therefore open, proving transitivity.
		If $\G$ is reductive, its radical is central, so $\m$ is central.
		
		By Hochschild's theorem~\cite[Theorem~XII.2.2, p.~137]{Hochschild}
		(see also~\cite[Lemma~2.9]{BM}),
		every connected subgroup of a simply connected solvable Lie group
		is closed and simply connected. Here is a direct argument in the
		setting at hand. Let $S$ be simply connected and solvable and let
		$B$ be a connected Lie subgroup. Induct on $\dim S$, the case of
		dimension zero being immediate. A nonzero Lie algebra character
		integrates to a surjection $\chi:S\to\R$. Choose $X$ with
		$d\chi(X)=1$. Multiplication $(k,t)\mapsto k\exp(tX)$ identifies
		$\ker\chi\times\R$ diffeomorphically with $S$, so $\ker\chi$ is
		connected and simply connected. If $B\subseteq\ker\chi$, induction
		applies directly. Otherwise choose $X$ in the Lie algebra of $B$ with $d\chi(X)=1$.
		The same splitting within $B$ shows that $B\cap\ker\chi$ is connected.
		By induction it is closed and simply connected in $\ker\chi$.
		Under the splitting of $S$, the subgroup $B$ corresponds to
		$(B\cap\ker\chi)\times\R$, proving both assertions. Apply this
		argument to $S=G_D$ and $B=H_D$.
	\end{proof}
	
	Solvability alone does not suffice. The following examples illustrate
	two different obstructions, even in the presence of a nondegenerate
	form satisfying the closure identity.
	
	\begin{example}
		Let $\mathfrak a$ have basis $e_1,\ldots,e_6$ with the only nonzero
		brackets up to skew-symmetry given by $[e_1,e_j]=e_{j+1}$ for
		$2\leq j\leq5$. This nilpotent Lie algebra has a closed nondegenerate
		form $e^{16}+e^{25}-e^{34}$, as one checks on triples containing
		$e_1$. Yet $\dim\mathfrak a'=4>3$, so Proposition~\ref{prop:liesub}
		rules out every homogeneous symplectic structure on $\mathfrak a$.
		More generally, the Lie algebra $\R e\ltimes_A V$ with $V$ abelian
		cannot admit such a structure if $2\operatorname{rank}A>1+\dim V$.
	\end{example}
	
	\begin{example}\label{ex:four}
		On the real vector space $\mathfrak b_4$ with basis $e_1,\ldots,e_4$ set
		\[
		[e_1,e_2]=e_2,\quad [e_1,e_3]=e_3,\quad
		[e_1,e_4]=-e_4,\quad [e_2,e_3]=e_4,
		\]
		with all remaining products zero up to skew-symmetry. The only
		nonzero basic Jacobiator up to permutation is $J(e_1,e_2,e_3)=3e_4$.
		For $x=\sum x_i e_i$ one has $[e_4,x]=x_1e_4$ and
		$J(x,y,[x,z])=x_1J(x,y,z)$, verifying \eqref{malcev}.
		Here $(\mathfrak b_4)^{(2)}=\R e_4$ and $(\mathfrak b_4)^{(3)}=0$. The form
		$2e^{14}+e^{23}$ is closed and nondegenerate.
		
		For any alternating form $\eta$ satisfying both identities, write
		$\eta_{ij}=\eta(e_i,e_j)$. Closure on $(e_1,e_2,e_3)$ gives
		$2\eta_{23}-\eta_{14}=0$. Since $D(e_1,e_2)e_1=-2e_2$ and
		$D(e_1,e_2)e_3=-e_4$, invariance gives
		$2\eta_{23}+\eta_{14}=0$. Thus $\eta_{14}=\eta_{23}=0$.
		Moreover, $D(e_1,e_4)$ sends $e_1$ to $-2e_4$ and annihilates the
		other basis vectors, so $\eta_{24}=\eta_{34}=0$. Hence $e_4\in\ker\eta$.
		
		This obstruction persists in $\mathfrak b_4\oplus C$ for every Malcev algebra
		$C$. Indeed, restriction gives $\eta(e_4,\mathfrak b_4)=0$, while closure on
		$(e_2,e_3,c)$ gives $\eta(e_4,c)=0$ for every $c\in C$.
	\end{example}
	
	\noindent\textit{Minimal dimension.} The smallest dimension of a non-Lie homogeneous symplectic Malcev
	algebra is six. In dimension two the alternating Jacobiator vanishes.
	Over $\C$ the only four-dimensional non-Lie Malcev algebra up to
	isomorphism is the one in Example~\ref{ex:four}
	(see~\cite[Eq.~(1), p.~691]{K70} and~\cite[Section~1.14.1]{KKP}).
	The calculation in Example~\ref{ex:four} works over $\C$,
	so complexification also excludes the real case. Example~\ref{ex:six}
	attains the bound over both fields.
	
	We next return to the reduction problem. The solvability theorem
	allows us to remove the nilpotence hypothesis from
	Theorem~\ref{thm:lagrangian}. Over $\R$ one must allow reductions by
	planes as well as by lines.
	
	\begin{theorem}\label{thgen}
		Every real homogeneous symplectic Malcev algebra admits a sequence of
		symplectic reductions to zero by isotropic ideals of dimension one
		or two. It admits a Lagrangian subalgebra invariant under $\h_D$.
		Over $\C$ one may use only lines.
	\end{theorem}
	\begin{proof}
		By Theorem~\ref{sol} and Lemma~\ref{lem:triangular},
		the complexification admits a complete flag preserved by all $L_x$
		and lowered by $\h_D$.
		We prove the assertion by induction, keeping a Lie algebra
		$\mathfrak k$ of symplectic derivations that contains $\h_D$ and
		acts strictly upper triangularly in a common complex basis in which
		the $L_x$ are upper triangular. Initially take $\mathfrak k=\h_D$.
		The zero algebra requires no reduction.
		
		Let $P$ be the first complex line in the flag. It is an ideal and
		$\mathfrak k$ annihilates it. Over $\C$ take $I=P$. Over $\R$, if
		$P$ is fixed by conjugation, take its real form. Otherwise let $I$
		be the real plane with complexification $P\oplus\overline P$.
		It is an abelian ideal since
		$[P,\overline P]\subseteq P\cap\overline P=0$, and $\mathfrak k$
		annihilates it.
		
		If this plane is not isotropic, the restriction of $\omega$ to $I$
		is nondegenerate. Fix $i\in I$ and $x\in\m$.
		Each term of
		\[
		D(x,i)y=[x,[i,y]]-[i,[x,y]]+[[x,i],y]
		\]
		belongs to $I$ because $I$ is an ideal. All three terms vanish if
		$y\in I$, since $[I,I]=0$. For $j\in I$ we therefore have
		$\omega(D(x,i)y,j)=-\omega(y,D(x,i)j)=0$. Thus the image of
		$D(x,i)$ lies in $I\cap I^\perp=0$. Evaluating at $y=x$ gives
		\[
		0=D(x,i)x=[x,[i,x]]-[i,[x,x]]+[[x,i],x]
		=-2[x,[x,i]]=-2L_x^2 i .
		\]
		For each fixed $x$ this holds for every $i\in I$, so
		$(L_x|_I)^2=0$. On the other hand $L_x$ preserves the two lines
		$P$ and $\overline P$ and hence acts diagonally on $I_\C$.
		Both eigenvalues must be zero. The plane is therefore
		central and we replace it by any real line in it. In all cases
		we have a nonzero isotropic ideal $I$ annihilated by $\mathfrak k$.
		
		Put $U=I^\perp$. The operators in $\mathfrak k$ and the $L_u$ for
		$u\in U$ preserve $I$ and $U$. Intersecting the original flag with
		$U_\C$, projecting to $(U/I)_\C$ and deleting repetitions gives a
		complete flag. The induced derivations still lower the flag strictly,
		and the induced left multiplications preserve it. By
		\eqref{inducedD} the induced derivations contain the inner
		derivations of the quotient. We may therefore apply induction to
		$U/I$ with this induced action. As in Theorem~\ref{thm:lagrangian},
		the inverse image of the resulting invariant Lagrangian subalgebra
		is invariant and isotropic, of dimension
		$\dim I+\frac12(\dim\m-2\dim I)=\frac12\dim\m$.
	\end{proof}
	
	\begin{remark}
		The invariance in Theorem~\ref{thgen} concerns $\h_D$.
		For instance, let $V$ be a nonzero symplectic vector space and
		consider $(\operatorname{Sp}(V)\ltimes V)/\operatorname{Sp}(V)$
		with the translation complement. Its tangent bracket is zero and
		$\h_D=0$. Every Lagrangian plane is therefore $\h_D$-stable.
		Yet the full isotropy acts transitively on nonzero vectors, so it
		preserves no Lagrangian plane. This presentation admits no
		foliation invariant under the full group with Lagrangian leaves.
	\end{remark}
	
	\begin{example}\label{ex:flag}
		Regard $\mathfrak{aff}(\C)=\C\oplus\C$ as a real Lie algebra with
		\[
		[(a,u),(b,v)]=(0,av-bu),\qquad
		\omega((a,u),(b,v))=\operatorname{Re}(av-bu).
		\]
		The form is nondegenerate and closed, being the composition of the
		bracket with $(a,u)\mapsto\operatorname{Re}u$. The derived ideal
		$V=0\oplus\C$ is Lagrangian, so \eqref{inv} follows from
		\eqref{polar} with $J=0$. Every ideal containing $(a,u)$ with
		$a\ne0$ contains $V$ by bracketing with translations. Inside $V$ no
		real line is stable under multiplication by the imaginary unit.
		Thus no real one-dimensional ideal exists, and reduction by the
		plane $V$ is necessary.
	\end{example}
	
	We turn to dimension six. We first ask whether a non-Lie
	example can fail to be nilpotent. The key observation applies
	in any dimension. In the spectral argument we work over $\C$ and
	extend real forms complex bilinearly.
	
	Fix $h\in\m$, put $T=L_h$, and write
	\[
	V_\lambda=\ker(T-\lambda\Id)^{\dim\m},\qquad
	\mathfrak n_0=V_0,\qquad V_*=\bigoplus_{\lambda\ne0}V_\lambda.
	\]
	We take $V_\lambda=0$ when $\lambda$ is absent from the spectrum.
	
	\begin{Lem}\label{lor}
		Distinct nonzero generalized eigenspaces of $T$ are orthogonal, and
		$V_*\perp\mathfrak n_0'$. The bracket satisfies the weight rule
		\eqref{sameweight} below.
	\end{Lem}
	\begin{proof}
		Writing $J_h(x,y)=J(h,x,y)$, we obtain from the Malcev identity
		and \eqref{Jc}
		\begin{align}
			J_h(Tx,y)=J_h(x,Ty)&=-TJ_h(x,y),\label{weights}\\
			\omega(h,J_h(x,y))&=2\omega(Tx,Ty).\label{weightpair}
		\end{align}
		These identities hold for every $h$. In particular,
		$J_h(V_\lambda,V_\mu)\subseteq V_{-\lambda}\cap V_{-\mu}$,
		as one sees by moving powers of $T-\lambda\Id$ across $J_h$.
		Since $J_h(x,y)=[Tx,y]+[x,Ty]-T[x,y]$, we have
		\begin{equation}\label{sameweight}
			[V_\lambda,V_\mu]\subseteq
			\begin{cases}
				V_{\lambda+\mu},&\lambda\ne\mu,\\
				V_{2\lambda}+V_{-\lambda},&\lambda=\mu.
			\end{cases}
		\end{equation}
		Indeed, on bilinear maps from $V_\lambda\times V_\mu$ to $V_\nu$,
		let $U,V$ denote precomposition by $T$ in the first and second
		arguments, and $S$ postcomposition by $T$. The operator $U+V-S$
		takes the projected bracket to the corresponding component of $J_h$.
		It is $(\lambda+\mu-\nu)\Id$ plus a sum of commuting nilpotents,
		and is therefore invertible unless $\nu=\lambda+\mu$.
		This proves \eqref{sameweight}. For $\lambda\ne\mu$ nonzero,
		$J_h(V_\lambda,V_\mu)=0$, so \eqref{weightpair} gives
		$\omega(TV_\lambda,TV_\mu)=0$. Both restrictions of $T$ are
		invertible. Finally \eqref{polar} on $(h,x,u,v)$ with $x\in V_*$
		and $u,v\in\mathfrak n_0$ gives $2\omega(Tx,[u,v])=0$ since both
		Jacobiators vanish.
	\end{proof}
	
	\begin{Lem}\label{lem:isoweights}
		If $V_*$ is isotropic, then $V_*$ is an abelian ideal and
		$\m'=\mathfrak n_0'\oplus V_*$.
	\end{Lem}
	\begin{proof}
		The weight rule alone allows $[V_\lambda,V_{-\lambda}]$ to have a
		component in $\mathfrak n_0$. To deal with all such brackets at
		once, take $x,y,z\in V_*$. Since $J_h(V_*,V_*)\subseteq V_*$,
		the polarized identity \eqref{polar} gives
		\[
		2\omega(Tx,[y,z])
		=\omega(J_h(x,y),z)-\omega(J_h(x,z),y)=0.
		\]
		As $TV_*=V_*$, this proves $[V_*,V_*]\perp V_*$. For
		$t\in\mathfrak n_0$ we also have
		\[
		\omega([y,z],t)=-\omega([z,t],y)-\omega([t,y],z)=0
		\]
		by \eqref{sameweight} and isotropy. Nondegeneracy now gives
		$[V_*,V_*]=0$. Finally $[\mathfrak n_0,V_*]=V_*$, since
		$h\in\mathfrak n_0$ and $T$ is invertible on $V_*$. This proves
		both assertions.
	\end{proof}
	
	\begin{Lem}\label{lem:forced}
		For any $h$, if $\lambda\ne0$ and $\omega|_{V_\lambda}\ne0$, then
		both $-\lambda$ and $2\lambda$ are eigenvalues of $L_h$.
	\end{Lem}
	\begin{proof}
		Since $T$ is invertible on $V_\lambda$, we may choose $x,y$
		there with $\omega(Tx,Ty)\ne0$. By \eqref{weightpair},
		$J_h(x,y)$ is a nonzero vector of $V_{-\lambda}$. If $2\lambda$ were
		absent, the bracket $\beta$ on $V_\lambda\times V_\lambda$ would
		take values in $V_{-\lambda}$. In the notation above,
		$J_h=(U+V-S)\beta$ on this block. Since $U+V-S$ is invertible and
		commutes with $U,V,S$, \eqref{weights} gives
		$U\beta=V\beta=-S\beta$. Thus $J_h(x,y)=3[Tx,y]$. Closure and
		\eqref{weightpair} now give
		\[
		2\omega(Tx,Ty)=3\omega(h,[Tx,y])
		=3\omega(T^2x,y)+3\omega(Tx,Ty).
		\]
		In other words, $(3U^2+UV)\omega=0$ on this block.
		On scalar bilinear forms on $V_\lambda$, the operator $3U^2+UV$
		is $4\lambda^2\Id$ plus a nilpotent. This contradicts
		$\omega|_{V_\lambda}\ne0$.
	\end{proof}
	
	\begin{Lem}\label{lem:smallnil}
		Every six-dimensional non-Lie homogeneous symplectic Malcev algebra
		is nilpotent.
	\end{Lem}
	\begin{proof}
		Fix the flag of Lemma~\ref{lem:triangular}, using
		Theorem~\ref{sol}. If every diagonal entry of $L_x$
		vanishes identically as a function of $x$, any product of six left
		multiplications vanishes and the conclusion follows. Otherwise
		choose $h$ outside the kernels of the nonzero diagonal functionals.
		Then $V_*\ne0$ and $\dim\mathfrak n_0\le5$.
		
		The subalgebra $\mathfrak n_0$ is nilpotent. Indeed, intersect
		the flag with $\mathfrak n_0$ and delete repetitions. Each
		successive quotient embeds in a one-dimensional quotient of the
		original flag on which $T$ acts by zero. By the choice of $h$ the
		corresponding diagonal functional vanishes identically. Hence every
		$L_t$ with $t\in\mathfrak n_0$ lowers the induced flag. For
		$d=\dim\mathfrak n_0$ this gives $\mathfrak n_0^{d+1}=0$.
		
		By Lemma~\ref{lor}, $V_*\perp\mathfrak n_0'$.
		Suppose now that $V_*$ is isotropic.
		Lemma~\ref{lem:isoweights} would give
		$\m'=\mathfrak n_0'\oplus V_*$. We need only check that
		$\mathfrak n_0'$ is isotropic to reach a contradiction. If $\mathfrak n_0$
		is Lie, this follows from \eqref{polar}. Otherwise it needs at
		least three generators~\cite[p.~99]{Kuzmin}. In any nilpotent
		algebra $\mathfrak a$, lifts of a basis of $\mathfrak a/\mathfrak a'$
		generate $\mathfrak a$. Indeed, if $\mathfrak u$ is the subalgebra
		they generate, then $\mathfrak a=\mathfrak u+\mathfrak a^k$ implies
		$\mathfrak a'\subseteq\mathfrak u+\mathfrak a^{k+1}$, and we iterate
		starting with $k=2$. Thus $\dim\mathfrak n_0'\le2$. The last nonzero power of $\mathfrak n_0$ lies in
		$\mathfrak n_0'$ and is central and orthogonal to $\mathfrak n_0'$
		by closure. Hence $\mathfrak n_0'$ is again isotropic, contradicting
		Corollary~\ref{cor:lie}.
		
		By Lemma~\ref{lor} there exists a nonzero $\lambda$
		with $\omega|_{V_\lambda}\ne0$. In particular $\dim V_\lambda\ge2$.
		Lemma~\ref{lem:forced} supplies two further weights.
		It follows that $4\le\dim V_*\le5$. Both $V_{-\lambda}$ and
		$V_{2\lambda}$ are isotropic. Otherwise the same argument would
		require a second dimension in that space and a further weight
		$-2\lambda$ or $4\lambda$, giving $\dim V_*\ge6$. By orthogonality their sum lies in the radical of
		$\omega|_{V_*}$. Nondegeneracy on $\m$ embeds this radical in
		$\mathfrak n_0^*$ by pairing. Therefore
		\[
		2\le\dim V_{-\lambda}+\dim V_{2\lambda}
		\le\dim\mathfrak n_0=6-\dim V_*\le2.
		\]
		All inequalities are equalities. The generalized eigenspaces for $0$ and $\lambda$ are
		planes, the two other spaces are lines, and no further weight occurs.
		
		Choose a basis $x,y$ of $V_\lambda$ and write $[x,y]=u+v$ with
		$u\in V_{-\lambda}$ and $v\in V_{2\lambda}$. We show that
		$v-2u$ is orthogonal to $\mathfrak n_0$. The nilpotent plane
		$\mathfrak n_0$ is abelian. Hence for $t\in\mathfrak n_0$,
		$J_h(t,V_*)=0$ implies $[T,L_t]|_{V_*}=0$.
		Consequently $T_s=L_{h+st}$ preserves all three nonzero weight
		spaces. For small $s$ their spectra remain disjoint and nonzero.
		On the plane the eigenvalue must stay double, say $\lambda_s$,
		since distinct eigenlines would be orthogonal by
		\eqref{weightpair}. Lemma~\ref{lem:forced} applies to $h+st$ without any
		genericity assumption and gives the eigenvalues $-\lambda_s$
		and $2\lambda_s$ on the respective lines by continuity.
		
		On a plane, alternation gives
		\[
		[T_sx,y]+[x,T_sy]=2\lambda_s[x,y],\qquad
		\omega(T_sx,T_sy)=\lambda_s^2\omega(x,y),
		\]
		since the trace and determinant are $2\lambda_s$ and $\lambda_s^2$
		even for a Jordan block. Thus $J_{h+st}(x,y)=3\lambda_s u$.
		Equation~\eqref{weightpair} and closure yield
		\[
		\omega(h+st,u)=\tfrac23\lambda_s\omega(x,y),\qquad
		\omega(h+st,u+v)=2\lambda_s\omega(x,y).
		\]
		Therefore $\omega(h+st,v-2u)=0$ for all small $s$. Comparing
		coefficients gives $\omega(t,v-2u)=0$ for every $t\in\mathfrak n_0$.
		But $v-2u$ is already orthogonal to $V_*$ and $u\ne0$, a
		contradiction.
	\end{proof}
	
	\begin{theorem}\label{thm:six}
		Every six-dimensional real non-Lie homogeneous symplectic
		Malcev algebra is symplectically isomorphic to exactly one of the
		two models $(\m_\varepsilon,\omega_0)$, $\varepsilon=\pm1$, where
		\begin{equation}\label{sixlist}
			\begin{gathered}
				[e_1,e_2]=e_4,\quad [e_1,e_3]=\varepsilon e_5,\quad
				[e_2,e_5]=e_6,\quad [e_3,e_4]=-\varepsilon e_6,\\
				\omega_0=e^{16}+e^{23}+e^{45}.
			\end{gathered}
		\end{equation}
		All unlisted products vanish up to skew-symmetry. Both algebras
		are nilpotent of class three. Over $\C$ the two pairs are equivalent.
	\end{theorem}
	\begin{proof}
		By Lemma~\ref{lem:smallnil} the algebra is nilpotent.
		As in its proof, the algebra needs at least three generators and
		lifts of a basis of $\m/\m'$ suffice. Hence $\dim\m'\le3$.
		By Corollary~\ref{cor:lie}
		the restriction to $\m'$ has rank at least two. Its radical contains
		the last nonzero power, since closure gives $Z(\m)\perp \m'$.
		Thus $\dim \m'=3$ and $\m'\cap (\m')^\perp=\R f$ is central.
		
		We claim that $\mathcal J(\m)=\R f$. If $\dim\m^3=1$, then
		$0\ne\mathcal J(\m)\subseteq\m^3$, and the latter is the last
		nonzero power, hence equals $\R f$. Otherwise $\dim\m^3=2$, $\m^4=\R f$ and $\m^5=0$,
		since $\m^3$ cannot be central. Sagle's identity in
		Lemma~\ref{lem:malcevtest} gives $[\m',\m']\subseteq\m^4$. Applied
		to $(x,z,y,v)$ with $v\in \m'$, it now gives
		\[
		C_v(x,y,z):=[[x,y],[z,v]]=[[[x,z],y],v].
		\]
		Indeed, the other three terms lie in $[\m^4,\m]$ or
		$[[\m',\m'],\m]$. The two expressions show that $C_v$ is alternating.
		Since $\m'/\m^3$ is a line, write $[x,y]=\beta(x,y)d$ modulo
		$\m^3$, where $d\in \m'\setminus\m^3$. The plane $\m^3$ contains
		the central line and is abelian, whence
		$C_v(x,y,z)=\beta(x,y)[d,[z,v]]$. Setting $z=x$ gives
		$[d,[x,v]]=0$ for every $x$ outside the radical of $\beta$,
		and hence for all $x$ by linearity. Thus $[\m',\m^3]=0$.
		
		Since $[\m',\m^3]=0$ and $[\m,\m^3]=\m^4$ is central,
		$J(\m,\m,\m^3)=0$. The Malcev identity now yields
		\[
		0=J(x,y,[x,y])=\beta(x,y)J(x,y,d).
		\]
		As $\beta$ is a nonzero bilinear form, the polynomial map
		$(x,y)\mapsto J(x,y,d)$ vanishes on a dense open set and hence
		everywhere. Thus $J(\m,\m,\m')=0$. By alternation, $J$ factors
		through a linear map
		\[
		\overline J:\bigwedge\nolimits^3(\m/\m')\longrightarrow\m',
		\qquad \bar x\wedge\bar y\wedge\bar z\longmapsto J(x,y,z).
		\]
		Its domain has dimension one because $\dim(\m/\m')=3$, and the
		map is nonzero because $\m$ is non-Lie. Its image $\mathcal J(\m)$
		is therefore a line.
		
		Choose lifts $x,y,z$ of a basis of $\m/\m'$ and set $j=J(x,y,z)$.
		The Malcev identity gives $[j,x]=J(x,y,[x,z])=0$, and cyclic
		permutation gives $[j,y]=[j,z]=0$. For $u\in\m'$ the factorization
		gives $J(x+u,y,z)=j$, so the same argument yields $[j,x+u]=0$
		and hence $[j,u]=0$. Thus $j$ is central. By \eqref{center},
		\[
		0\ne\mathcal J(\m)=\R j\subseteq Z(\m)\cap\m'
		\subseteq\m'\cap(\m')^\perp=\R f.
		\]
		This proves the claim.
		
		For $z,t\in f^\perp$, equation~\eqref{polar} yields
		$[z,t]\in \m'\cap (\m')^\perp=\R f$. Thus reduction by the intrinsic
		Jacobian line always gives an abelian base, independently of
		any other choice of reduction. On this four-dimensional base,
		$A^3=0$. If $A^2\ne0$, the Jordan blocks have sizes three and one,
		so $A\base$ is a plane containing $A^2\base$ and orthogonal to it.
		This contradicts non-isotropy of $A\base$. Hence $A^2=0$ and
		$P_0=A\base=\ker A$ is a symplectic plane.
		
		In \eqref{markedalpha} with $a=1$ and $P=\Id$, the change in
		$\alpha$ is $x\mapsto\sigma(Av,x)+2\sigma(v,Ax)$. This map from
		$\base$ to $\base^*$ is injective, since testing on $P_0$ first gives $Av=0$
		and then $v\perp P_0$. It is therefore possible to eliminate $\alpha$.
		In symplectic bases of $P_0^\perp$ and $P_0$, the matrix of
		$A:P_0^\perp\to P_0$ is invertible. The Jacobian ideal is intrinsic, so every symplectic
		isomorphism preserves the distinguished line. Consequently
		Proposition~\ref{prop:marked} applies to every isomorphism between
		these reduced presentations. Since the base is abelian,
		$PA'=aAP$, and $P$ sends $\operatorname{Im}A'$ and its symplectic
		orthogonal onto the corresponding planes for $A$. In symplectic
		bases the two restrictions of $P$ have determinant one. If $B,B'$
		denote the matrices of the maps between the respective planes,
		then $\det B'=a^2\det B$. Thus the sign is intrinsic over $\R$.
		Conversely choose $a=|\det B|^{-1/2}$. The matrix
		$\operatorname{diag}(1,\varepsilon)(aB)^{-1}$ has determinant one
		for $\varepsilon=\operatorname{sgn}(\det B)$, so a symplectic change
		of target basis gives the desired representative. These changes
		preserve $\alpha=0$ by \eqref{markedalpha} with $v=0$.
		Substituting $Ae_2=e_4$, $Ae_3=\varepsilon e_5$ in
		\eqref{betaA} gives \eqref{sixlist} as in
		Example~\ref{ex:reconstruct}. Both signs occur by
		Corollary~\ref{cor:abelianbase}, and over
		$\C$ every nonzero determinant can be scaled to one.
	\end{proof}
	
	\begin{remark}
		The two signs distinguish symplectic pairs on a single real algebra.
		Indeed, in $\m_\varepsilon$ the basis
		$(e_1,e_2,e_3,e_4,\varepsilon e_5,\varepsilon e_6)$ gives the
		multiplication table for $\m_+$. This is the real multiplication table of
		$M_2^{-1}$ in Kaygorodov, Popov and Volkov~\cite[Table~6.1 of the preprint]{KPV}, where the classification is
		over $\C$. The basis change above is real. Pulling the two forms
		back to $\m_+$ gives representatives
		\[
		e^{23}+\varepsilon(e^{16}+e^{45}),\qquad \varepsilon=\pm1.
		\]
		Thus Theorem~\ref{thm:six} determines which underlying algebra
		occurs and separates the two real automorphism orbits of forms.
	\end{remark}
	
	\section{Pre-Malcev products and invariant connections}
	\label{Sconn}
	
	On a symplectic Lie group, the left-symmetric product determined by
	the symplectic form defines a flat torsion-free connection. On a
	reductive homogeneous space of Malcev type the same construction
	raises two distinct questions. When is the product left-symmetric?
	When is the corresponding invariant connection flat? The difference
	between the two questions comes from the isotropy term in the
	curvature.
	
	Let $(G/H,\Omega)$ be a symplectic reductive homogeneous space of
	Malcev type and let $(\m,\omega)$ be its tangent algebra at the origin.
	For $A\in\operatorname{End}(\m)$ write $A^\dagger$ for the adjoint
	defined by $\omega(Au,v)=\omega(u,A^\dagger v)$. Define
	\begin{equation}\label{prodP}
		x\cdot y=P_xy,\qquad
		\omega(P_xy,z)=-\omega(y,[x,z]),\qquad P_x=-L_x^\dagger .
	\end{equation}
	By closure, $P_xy-P_yx=[x,y]$. This is the compatible pre-Malcev
	product of Ren and Zhang~\cite[Proposition~4.4]{RZ}. Recall that a
	product with Malcev commutator is pre-Malcev when its left
	multiplications give a representation of the commutator algebra.
	Equivalently, the split product
	$[(x,u),(y,v)]=([x,y],P_xv-P_yu)$ on $\m\oplus\m$ is Malcev.
	Here the representation is obtained from the coadjoint representation
	by the identification $u\mapsto\omega(u,\cdot)$.
	
	In the notation of Abouqateb and Dani~\cite[Eq.~(1.1)]{AD}, the
	invariant connection $\nabla^{a,b}$ has Nomizu map
	\[
	\Lambda^{a,b}_x=aL_x+bP_x,\qquad a,b\in\R.
	\]
	In particular, \eqref{prodP} gives precisely their zero-one
	connection $\nabla^{0,1}$. We use the curvature convention of~\cite[Eq.~(2.5)]{AD}. For an invariant connection with Nomizu map $\Lambda$,
	the torsion and curvature at the origin are
	\begin{equation}\label{nomizu6}
		\mathcal T(x,y)=\Lambda_xy-\Lambda_yx-[x,y],\quad
		R(x,y)=[\Lambda_x,\Lambda_y]-\Lambda_{[x,y]}-D(x,y).
	\end{equation}
	For this family, $\mathcal T^{a,b}(x,y)=(2a+b-1)[x,y]$. Moreover,
	$\Lambda^{a,b}_x+(\Lambda^{a,b}_x)^\dagger=(a-b)(L_x-P_x)$.
	If the binary product is nonzero, the unique torsion-free member
	preserving $\Omega$ is therefore $\nabla^{1/3,1/3}$, as in~\cite[Theorem~1.1]{AD}. Indeed, $L=P$ would imply
	$2[x,y]=[x,y]$ for all $x,y$.
	
	\begin{theorem}\label{0th}
		Put $J_{x,y}z=J(x,y,z)$. The product \eqref{prodP} and the
		torsion-free connection $\nabla^{0,1}$ satisfy
		\begin{align}
			[P_x,P_y]-P_{[x,y]}&=J_{x,y}^\dagger,\label{prelie6}\\
			R^{0,1}(x,y)&=-2P_{[x,y]}.\label{curv01}
		\end{align}
		In particular, the product is left-symmetric if and only if $\m$ is
		a Lie algebra. The connection is flat if and only if
		$[\m,[\m,\m]]=0$.
	\end{theorem}
	\begin{proof}
		By \eqref{D}, $[L_x,L_y]=L_{[x,y]}-J_{x,y}$. Taking negative
		adjoints gives \eqref{prelie6}, since
		$[P_x,P_y]=-[L_x,L_y]^\dagger$. Also,
		$J_{x,y}=2L_{[x,y]}-D(x,y)$ and $D(x,y)^\dagger=-D(x,y)$.
		Consequently,
		\[
		J_{x,y}^\dagger=D(x,y)-2P_{[x,y]}.
		\]
		Subtracting the isotropy term gives \eqref{curv01}.
		Left-symmetry means that the associator
		$(x\cdot y)\cdot z-x\cdot(y\cdot z)$ is symmetric in $x,y$,
		or equivalently that the left-hand side of \eqref{prelie6}
		vanishes. Finally, $P_u=0$ if and only if $u\in Z(\m)$.
	\end{proof}
	
	Abouqateb and Dani prove that the zero-one connection is flat exactly
	when $[[\m,\m]_{\h},\m]_{\G}=0$~\cite[Proposition~3.3]{AD}.
	Here this means $D=0$, or equivalently $\m^3=0$ by
	\eqref{thirdpower}. Formula~\eqref{curv01} also gives information when the curvature does
	not vanish.
	
	\begin{pro}\label{prop:parallel6}
		For the zero-one connection the common kernel of the curvature
		endomorphisms at $o$ is $(\m^3)^\perp$, where
		$\m^3=[\m,[\m,\m]]$. Evaluation at $o$ identifies this space with
		the space of germs of parallel vector fields at $o$. In particular,
		the dimension of the latter is $\dim\m-\dim\m^3$.
	\end{pro}
	\begin{proof}
		By \eqref{curv01},
		\[
		\omega(R^{0,1}(x,y)v,z)=2\omega(v,[[x,y],z]).
		\]
		This proves the kernel assertion. The subspace $\m^3$ is an ideal
		preserved by the isotropy group, since the latter acts by
		automorphisms of the binary product. Thus $W=(\m^3)^\perp$ defines
		an invariant subbundle. For $v\in W$ and $u\in\m^3$ we have
		$\omega(P_xv,u)=-\omega(v,[x,u])=0$.
		Hence $P_xW\subseteq W$, so the subbundle is parallel. Indeed, in a
		frame obtained from a local section of $G\to G/H$, the connection
		matrices take values in $\rho(\h)+P(\m)$, both summands preserving
		$W$. The induced connection is flat by the kernel assertion. Every
		$v\in W$ therefore extends uniquely to a local parallel field as a
		germ. Conversely, curvature annihilates every parallel field.
	\end{proof}
	
	The preceding kernel also controls right multiplication. For
	$R_vx=P_xv$, a right identity is an element $v$ with $R_v=\Id$.
	By~\cite[Theorem~5.2]{ABDM}, in positive dimension the symplectic
	form admits an invariant primitive if and only if the isotropy
	group fixes a right identity.
	
	\begin{pro}
		For every $v$ fixed by $\h_D$ one has
		\[
		\m^2\subseteq\ker R_v,\qquad
		R_v(\m)\subseteq(\m^2)^\perp.
		\]
		In particular, no such $v$ is a right identity in positive dimension.
	\end{pro}
	\begin{proof}
		By \eqref{inv} and \eqref{thirdpower}, the fixed space
		of $\h_D$ is precisely $(\m^3)^\perp$, the common curvature kernel
		of Proposition~\ref{prop:parallel6}. For $u\in\m^2$,
		$\omega(R_vu,x)=-\omega(v,[u,x])=0$ for every $x$. Interchanging
		$u$ and $x$ proves the second inclusion. If $\m^2=0$, then $P=0$.
	\end{proof}
	
	The same adjoint calculation yields two flat connections on every
	space of Malcev type. They are dual with respect to $\Omega$ in the
	sense that $X\Omega(Y,Z)=\Omega(\nabla_XY,Z)+\Omega(Y,\nabla^*_XZ)$.
	
	\begin{pro}\label{prop:flatpair}
		The connections $\nabla^{-1,0}$ and $\nabla^{0,-1}$ are flat and
		dual to each other. Their torsions at the origin are respectively
		$-3[x,y]$ and $-2[x,y]$. More generally, putting $s=a+b$ and
		$Q_x=L_x-P_x$, one has
		\begin{equation}\label{family6}
			R^{a,b}(x,y)=(s^2-1)D(x,y)-(s+1)\Lambda^{a,b}_{[x,y]}
			-ab[Q_x,Q_y].
		\end{equation}
	\end{pro}
	\begin{proof}
		The two commutator identities are
		\[
		[L_x,L_y]=D(x,y)-L_{[x,y]},\qquad
		[P_x,P_y]=D(x,y)-P_{[x,y]}.
		\]
		Expanding $[\Lambda^{a,b}_x,\Lambda^{a,b}_y]$ as
		$as[L_x,L_y]+bs[P_x,P_y]-ab[Q_x,Q_y]$ gives
		\eqref{family6} by \eqref{nomizu6}. Both claimed flat
		connections have $s=-1$ and $ab=0$. Their Nomizu maps $-L_x$ and
		$-P_x$ are negative adjoints of each other, which proves duality.
		The torsions follow from \eqref{nomizu6}.
	\end{proof}
	
	\begin{corollary}
		The natural symplectic connection $\nabla^s=\nabla^{1/3,1/3}$ satisfies
		\[
		9R^s(x,y)=-5D(x,y)-5(L_{[x,y]}+P_{[x,y]})-[Q_x,Q_y].
		\]
		In particular, if $\nabla^{0,1}$ is flat, then $\nabla^s$ is flat
		if and only if the right multiplications of the pre-Malcev product
		commute.
	\end{corollary}
	\begin{proof}
		Substitute $a=b=1/3$ in \eqref{family6}. If $\m^3=0$, both
		$D(x,y)$ and $L_{[x,y]}$ vanish. Finally $Q_xy=-P_yx$.
	\end{proof}
	
	\begin{example}\label{fltfami}
		In Example~\ref{ex:six} one has $\m^3=\R e_6$. Hence $\nabla^{0,1}$
		has five independent local parallel fields although
		$R^{0,1}(e_1,e_2)e_1=2e_2$. To determine all flat members of the
		family, only two evaluations of \eqref{family6} are needed.
		With $s=a+b$ they give
		\[
		R^{a,b}(e_1,e_4)e_1=-ab\,e_4,\qquad
		R^{a,b}(e_2,e_3)e_1=-2(s^2-1)e_6.
		\]
		Thus flatness forces $ab=0$ and $s=\pm1$. For $s=1$ the two
		remaining candidates are excluded by
		$R^{1,0}(e_1,e_2)e_3=-2e_6$ and the preceding value of $R^{0,1}$.
		Consequently the only flat members are the two in
		Proposition~\ref{prop:flatpair}. Neither is torsion-free.
	\end{example}
	
	The failure of the two-parameter family to provide a flat torsion-free
	connection in Example~\ref{fltfami} leads us back to double
	extensions. The splitting used in Section~\ref{sec:double} supplies
	additional data for constructing an invariant connection.
	
	\begin{theorem}\label{flt}
		Let $(\m,\omega)$ be a symplectic double extension of an abelian
		symplectic algebra $(\base,\sigma)$ by $(A,\alpha)$ with $A^2=0$.
		There is a torsion-free flat symplectic Nomizu map invariant under
		$\h_D$. The subgroup $H_D$ is closed in $G_D$, and the resulting
		invariant connection on $G_D/H_D$ is geodesically complete. No restriction on
		$\alpha$ or on the rank of $\sigma|_{A(\base)}$ is needed.
	\end{theorem}
	\begin{proof}
		Let $v\in \base$ be defined by $\sigma(v,y)=-\alpha(y)$. Relative to
		$\m=\R e\oplus \base\oplus\R f$, define $\Lambda$ by
		\begin{equation}\label{flatnew}
			\begin{aligned}
				\Lambda_e e&=v,& \Lambda_e y&=\alpha(y)f,\\
				\Lambda_x e&=-Ax,& \Lambda_x y&=\sigma(Ax,y)f,
			\end{aligned}
			\qquad \Lambda_f=0,\quad \Lambda_u f=0
		\end{equation}
		for $x,y\in \base$ and $u\in\m$. The two entries in each row have been
		chosen so that $\Lambda_e$ and $\Lambda_x$ are infinitesimally symplectic.
		Indeed, each has the form
		\[
		S_w e=w,\quad S_w y=-\sigma(w,y)f,\quad S_w f=0
		\qquad(w\in \base).
		\]
		Thus $\Lambda_e=S_v$ and $\Lambda_x=S_{-Ax}$. Also
		\[
		\Lambda_e x-\Lambda_x e=Ax+\alpha(x)f,\qquad
		\Lambda_x y-\Lambda_y x=\beta_A(x,y)f,
		\]
		which proves the torsion identity.
		
		Let $C$ send $e$ to $f$ and vanish on $\base\oplus\R f$. Using $A^2=0$
		in \eqref{D} and \eqref{jacmixed} gives
		\[
		D(e,x)=-2\alpha(Ax)C,\quad
		D(x,y)=-2\sigma(Ax,Ay)C,\qquad D(f,u)=0.
		\]
		For example, $D(e,x)y=2\big(\beta_A(Ax,y)-\sigma(Ax,Ay)\big)f=0$.
		Since $CS_w=S_wC=0$ and $\Lambda_f=0$, we have
		$[D,\Lambda_u]=\Lambda_{Du}=0$ for all $D\in\h_D$. This proves infinitesimal
		invariance, which suffices for the connected standard isotropy group.
		
		Finally, $[S_w,S_{w'}]=-2\sigma(w,w')C$. Hence
		\[
		[\Lambda_e,\Lambda_x]=2\sigma(v,Ax)C=D(e,x),\qquad
		[\Lambda_x,\Lambda_y]=-2\sigma(Ax,Ay)C=D(x,y).
		\]
		As $\m'\subseteq A(\base)+\R f$ and $A^2=0$, we have $\Lambda_{[u,w]}=0$
		for all $u,w\in\m$. The curvature formula~\eqref{nomizu6} now
		gives $R^\Lambda=0$.
		
		Closedness of $H_D$ follows from Theorem~\ref{thm:global}.
		For completeness, lift a curve horizontally to $g(t)\in G_D$ using
		the reductive complement, and write $u=g^{-1}\dot g\in\m$ for its
		left logarithmic derivative. In the moving frame defined by $g(t)$,
		covariant differentiation of a vector with components $w(t)$ is
		$\dot w+\Lambda_u w$. Thus the geodesic equation is $\dot u=-\Lambda_u u$.
		Writing $u=r e+x+q f$ gives
		\[
		\dot r=0,\qquad \dot x=rAx-r^2v,\qquad
		\dot q=-r\alpha(x)-\sigma(Ax,x).
		\]
		The equation for $x$ is linear with constant coefficients and a
		constant forcing term. It has a solution for all real time, and so
		does the equation for $q$ by integration. The lift exists on every
		finite interval since its speed in any left-invariant Riemannian
		metric is bounded there and that metric is complete. Projection
		gives the required geodesic.
	\end{proof}
	
	\begin{corollary}
		The standard realization of every six-dimensional non-Lie
		homogeneous symplectic Malcev algebra admits a complete invariant
		flat torsion-free symplectic connection.
	\end{corollary}
	\begin{proof}
		Both normal forms in Theorem~\ref{thm:six} have $A^2=0$, so
		Theorem~\ref{flt} applies.
	\end{proof}
	
	\begin{example}\label{fltn}
		For Example~\ref{ex:reconstruct} the only nonzero products in
		\eqref{flatnew} are
		\[
		\Lambda_{e_2}e_1=-e_4,\quad \Lambda_{e_3}e_1=-e_5,\quad
		\Lambda_{e_2}e_5=e_6,\quad \Lambda_{e_3}e_4=-e_6.
		\]
		Here $\h_D=\R C$. By Example~\ref{fltfami}, this flat torsion-free
		symplectic connection lies outside the entire family $\nabla^{a,b}$.
		The equality $[\Lambda_{e_2},\Lambda_{e_3}]e_1=-2e_6=D(e_2,e_3)e_1$ makes the
		cancellation of the isotropy term explicit.
	\end{example}
	
	We conclude by relating the family $\nabla^{a,b}$ to the reduction in
	Section~\ref{Sred}. The following assertion is made at the
	level of Nomizu maps, so no global quotient of homogeneous spaces
	is required.
	
	\begin{pro}
		For every isotropic ideal $I$, put $U=I^\perp$ and let $q:U\to U/I$
		be the quotient map. For $x,y,z\in U$ and all $a,b\in\R$,
		\[
		q(\Lambda^{a,b}_xy)=\bar\Lambda^{a,b}_{qx}qy,\qquad
		q(R^{a,b}(x,y)z)=\bar R^{a,b}(qx,qy)qz.
		\]
		Here bars denote the operators obtained from the reduced algebra.
	\end{pro}
	\begin{proof}
		The assertion for $L$ follows from \eqref{red}. For $i\in I$,
		$\omega(P_xy,i)=-\omega(y,[x,i])=0$, so $P_xy\in U$. Moreover,
		\[
		\bar\omega(q(P_xy),qz)=-\bar\omega(qy,[qx,qz]_{\bar\m})
		=\bar\omega(\bar P_{qx}qy,qz).
		\]
		Nondegeneracy proves the first formula. The second follows from
		\eqref{nomizu6} and \eqref{inducedD}.
	\end{proof}
	
	\section{Flat symplectic connections on double extensions with abelian base}
	\label{Sr1}
	
	We now consider an abelian base $(\base,\sigma)$ with $A^3=0$,
	$A^2\in\mathfrak{sp}(\base,\sigma)$ and $\sigma|_{A(\base)}\ne0$.
	The last condition singles out the non-Lie case by Corollary~\ref{cor:abelianbase}. Retain the
	operators $S_w$ and $C$ of Theorem~\ref{flt}. The isotropy
	now has an additional term. Indeed, \eqref{D} gives
	\begin{equation}\label{iso7}
		D(e,x)=-2S_{A^2x}-2\alpha(Ax)C,\quad
		D(x,y)=-2\sigma(Ax,Ay)C,\quad D(f,\m)=0 .
	\end{equation}
	The term $S_{A^2x}$ explains why the construction for $A^2=0$
	requires a correction.
	
	Set $W=A^2(\base)$ and extend endomorphisms of $\base$ by zero on $e,f$.
	We first describe all invariant flat symplectic connections on the
	standard realization by equations on $\base$. In this section a symplectic
	connection is torsion-free and preserves the form.
	
	\begin{theorem}[Equations for invariant flat symplectic connections]\label{gen}
		Every $\h_D$-equivariant torsion-free symplectic Nomizu map has the form
		\begin{equation}\label{flN}
			\Lambda_e=H+S_v+bC,\qquad \Lambda_x=M_x+S_{Kx}+\lambda(x)C,\qquad \Lambda_f=0,
		\end{equation}
		where $x\in \base$, $H\in\mathfrak{sp}(\base,\sigma)$, $v\in \base$, $b\in\R$,
		$K=H-A$ and $\lambda(x)=-\sigma(v,x)-\alpha(x)$.
		The linear map $M:\base\to\mathfrak{sp}(\base,\sigma)$ satisfies
		$M_xy=M_yx$. The remaining equivariance conditions are
		\begin{equation}\label{fleq}
			Hw=0,\qquad M_w=0,\qquad 3\sigma(v,w)=-\alpha(w)
			\qquad(w\in W).
		\end{equation}
		Conversely, every choice of these data satisfying \eqref{fleq}
		gives an equivariant torsion-free symplectic map. The scalar $b$
		is unrestricted. Flatness is equivalent to
		the following additional equations for all $x,y\in \base$.
		\begin{align}
			[M_x,M_y]&=0,\quad M_xKy=M_yKx,\quad
			\sigma(Kx,Ky)=\sigma(Ax,Ay),\label{fl1}\\
			[H,M_x]&=M_{Ax},\qquad
			(H^2-2HA+3A^2)x=M_xv,\label{fl2}\\
			\sigma(v,(2H-3A)x)&=3\alpha(Ax).\label{fl3}
		\end{align}
	\end{theorem}
	\begin{proof}
		Since $\sigma|_{A(\base)}\ne0$, \eqref{iso7} gives
		$\h_D=\R C+S_W$, where $S_W=\{S_w:w\in W\}$.
		For $u\in \base\oplus\R f$, equivariance gives $[C,\Lambda_u]=0$.
		A symplectic endomorphism $U$ commuting with $C$ kills $f$.
		Indeed, commutation first gives $Uf=d f$, and evaluation on $e$
		then gives $d=-d$ by skew-adjointness. Thus $\Lambda_uf=0$ for such $u$.
		Torsion-freeness implies $\Lambda_f u=0$ there as well. It follows that
		$\Lambda_f=tC$ for some $t$ and $\Lambda_ef=tf$. Evaluating $[C,\Lambda_e]=\Lambda_f$
		on $e$ yields $-2t=t$, so every $\Lambda_u$ kills $f$.
		
		Every element of $\mathfrak{sp}(\m,\omega)$ killing $f$ has a unique
		decomposition $U+S_z+cC$ with $U\in\mathfrak{sp}(\base,\sigma)$.
		Indeed its value on $e$ determines $z,c$, and skew-adjointness
		determines the $f$-component on $\base$. In particular, before
		imposing torsion-freeness, write $\Lambda_e=H+S_v+bC$ and
		$\Lambda_x=M_x+S_{Kx}+\lambda(x)C$. Then
		\begin{align*}
			\Lambda_e x-\Lambda_x e&=(H-K)x-(\sigma(v,x)+\lambda(x))f,\\
			\Lambda_x y-\Lambda_y x&=M_xy-M_yx
			-\big(\sigma(Kx,y)+\sigma(x,Ky)\big)f.
		\end{align*}
		Comparing the first line with $Ax+\alpha(x)f$ gives $K=H-A$ and
		$\lambda(x)=-\sigma(v,x)-\alpha(x)$. With this value of $K$, the
		central coefficient in the second line is $\beta_A(x,y)$ by
		skew-adjointness of $H$. The remaining condition is $M_xy=M_yx$.
		
		For $w\in W$, equating $[S_w,\Lambda_e]$ to $\Lambda_w$ gives
		$M_w=0$, $-Hw=Kw$ and $2\sigma(v,w)=\lambda(w)$. Since $Aw=0$,
		these are \eqref{fleq}. They also imply $[S_w,\Lambda_x]=0$ since
		$M_xw=M_wx=0$ and $\sigma(w,Kx)=0$. For the converse, $[C,\Lambda_u]=0=\Lambda_{Cu}$ for all $u$
		by the displayed form of the maps and $\Lambda_f=0$. Together with
		the equations for $S_w$ and $[S_w,\Lambda_f]=0$, this checks
		equivariance on the entire isotropy algebra.
		
		For flatness the only possibly nonzero curvature components are
		those on $(x,y)$ and $(e,x)$, since $f$ is central, $D(f,\m)=0$
		and $\Lambda_f=0$. Using
		$[U,S_z]=S_{Uz}$ for $U\in\mathfrak{sp}(\base,\sigma)$ and
		$[S_z,S_{z'}]=-2\sigma(z,z')C$, we obtain
		\begin{align*}
			R(x,y)={}&[M_x,M_y]+S_{M_xKy-M_yKx}\\
			&+2\big(\sigma(Ax,Ay)-\sigma(Kx,Ky)\big)C,\\
			R(e,x)={}&[H,M_x]-M_{Ax}+S_{HKx-M_xv-KAx+2A^2x}\\
			&+\big(-2\sigma(v,Kx)-\lambda(Ax)+2\alpha(Ax)\big)C .
		\end{align*}
		The three summands in the decomposition of an endomorphism killing
		$f$ are independent. The first line and its central term give
		\eqref{fl1}. In the mixed component,
		$HK-KA+2A^2=H^2-2HA+3A^2$ and the coefficient of $C$ is
		$3\alpha(Ax)-\sigma(v,(2H-3A)x)$. Hence vanishing is equivalent to
		\eqref{fl2} and \eqref{fl3}, in both directions.
	\end{proof}
	
	The equations also settle completeness. Although the geodesic
	equation contains a quadratic term, the common kernel of the
	operators $M_x$ makes it possible to solve two linear equations
	in succession.
	
	\begin{theorem}\label{glo}
		On the standard realization of any non-Lie central double extension
		of an abelian symplectic algebra as above, every invariant flat
		torsion-free symplectic connection is geodesically complete.
	\end{theorem}
	\begin{proof}
		Put $N=\bigcap_{x\in\base}\ker M_x$. We first show that
		$M_xy\in N$ for all $x,y$. Indeed, symmetry and \eqref{fl1} give
		\[
		M_{M_xy}z=M_zM_xy=M_xM_zy=M_xM_yz .
		\]
		The operator $M_{M_xy}$ is skew-adjoint, while $M_xM_y$ is self-adjoint
		since the two skew-adjoint factors commute. Both vanish. Symmetry
		now gives $M_z(M_xy)=0$ for all $z$.
		
		For $n\in N$ we have $M_n=0$ by symmetry. Equations~\eqref{fl1} and \eqref{fl2} give
		\[
		M_xKn=M_nKx=0,\qquad M_xHn=HM_xn-M_{Ax}n=0.
		\]
		Thus $K,H$ and $A=H-K$ preserve $N$. In the moving frame of
		Theorem~\ref{flt}, write $u=re+x+qf$. The equation
		$\dot u=-\Lambda_u u$ becomes
		\[
		\begin{aligned}
			\dot r&=0,\\
			\dot x&=r(A-2H)x-r^2v-M_xx,\\
			\dot q&=-r^2b+r\sigma(v,x)-r\lambda(x)+\sigma(Kx,x).
		\end{aligned}
		\]
		Projection to $\base/N$ gives an affine linear equation with
		constant coefficients for the class of $x$. Its solution exists
		for all time. Since $M_{x+n}(x+n)=M_xx$ for $n\in N$, this solution
		determines the quadratic term for all time. The equation for $x$
		is now an inhomogeneous linear equation on $\base$. Finally $q$
		is obtained by integration. The horizontal lift exists on every
		finite interval as in Theorem~\ref{flt}.
	\end{proof}
	
	\begin{pro}
		Let $\Lambda$ define a complete invariant flat torsion-free symplectic
		connection on a standard realization $X_D=G_D/H_D$. Then
		\[
		\Phi_\Lambda:\G_D\longrightarrow
		\mathfrak{sp}(\m,\omega)\ltimes\m,\qquad
		B+x\longmapsto (B+\Lambda_x,x)
		\]
		integrates to an affine symplectic action of $G_D$ on $\m$ with
		stabilizer $H_D$ at zero. The orbit map $F:X_D\to\m$ is an affine
		symplectomorphism for the given connection and the ordinary flat
		connection on $\m$. In particular,
		\begin{equation}\label{affinecoordinates}
			F(\exp_{G_D}(B+x)H_D)=\int_0^1\exp(t(B+\Lambda_x))x\,dt .
		\end{equation}
	\end{pro}
	\begin{proof}
		For $x,y\in\m$ the two components of the homomorphism identity are
		$[\Lambda_x,\Lambda_y]=D(x,y)+\Lambda_{[x,y]}$ and
		$\Lambda_xy-\Lambda_yx=[x,y]$. These are flatness and zero torsion
		by \eqref{nomizu6}. Mixed brackets give equivariance, and on
		$\h_D$ the assertion follows from the inclusion into
		$\mathfrak{sp}(\m,\omega)$. Since $G_D$ is simply connected the
		homomorphism integrates. The connected subgroup $H_D$ fixes zero.
		Solving the affine linear equation for a one-parameter subgroup
		gives \eqref{affinecoordinates}.
		
		The resulting orbit map has differential $\Id$ at $o$, hence is
		a local symplectomorphism everywhere by equivariance. Along
		$\exp_{G_D}(tx)H_D$, the translated frame maps under $dF$ to
		$\exp(t\Lambda_x)$ acting on the initial frame. Its derivative at
		zero is $\Lambda_x$, so the pullback of the ordinary connection has
		the prescribed Nomizu map.
		
		Completeness defines $s(v)=\operatorname{Exp}^{\nabla}_o(v)$ on
		all of $\m$. Geodesics map to straight lines, so $F\circ s=\Id$.
		The image of $s$ is open by the inverse function theorem and closed
		as the fixed point set of $s\circ F$. Connectedness gives
		$s(\m)=X_D$. Thus $F$ is a diffeomorphism, which also proves that
		the entire stabilizer of zero is $H_D$.
	\end{proof}
	
	For the two models \eqref{sixlist}, take \eqref{flatnew}
	with $\alpha=0$ and write $x=\sum_i x_i e_i$. Here $\Lambda_x^2=0$
	since $\Lambda_x$ is of the form $S_w$ and $\sigma(w,w)=0$.
	Formula~\eqref{affinecoordinates} becomes
	\[
	F(\exp_{G_D}(x)H_D)
	= x-\tfrac12 x_1(x_2e_4+\varepsilon x_3e_5)
	+\tfrac12(x_2x_5-\varepsilon x_3x_4)e_6 .
	\]
	These coordinates are globally invertible by recovering $x_1,x_2,x_3$
	first, then $x_4,x_5$ and finally $x_6$.
	
	We first consider connections inducing the zero product on the reduction. Take $M=0$ and $b=0$.
	The resulting map is
	\begin{equation}\label{newansatz}
		\Lambda_e=H+S_v,\quad \Lambda_x=S_{Kx}+\lambda(x)C,\quad \Lambda_f=0,\qquad
		\lambda(x)=-\sigma(v,x)-\alpha(x).
	\end{equation}
	
	\begin{pro}\label{prop:ansatz}
		Assume $H^2=0$. The map \eqref{newansatz} is $\h_D$-equivariant and flat if and
		only if
		\begin{align}
			HA&=\tfrac32 A^2,\label{H7}\\
			\alpha A^2=0,\qquad \sigma(v,A^2\base)&=0,\qquad
			\sigma(v,(2H-3A)x)=3\alpha(Ax)\quad(x\in \base).
		\end{align}
		Here $\alpha A^2$ denotes the composition $\alpha\circ A^2$.
	\end{pro}
	\begin{proof}
		Equation~\eqref{fl2} gives $HA=\tfrac32A^2$. Taking adjoints
		gives $A^\dagger H=\tfrac32 A^2$, which implies \eqref{fl1}.
		Applying \eqref{fl3} to $Ax$ gives $\alpha A^2=0$.
		Since $HA^2=0$, \eqref{fleq} now reduces to $\sigma(v,W)=0$.
		These computations also give the converse.
	\end{proof}
	
	We first characterize the square-zero solutions of \eqref{H7}
	in arbitrary rank. The condition
	$H^2=0$ translates into an orthogonality requirement on a family
	of lifts of a basis of $W$.
	
	\begin{theorem}\label{thm:lift7}
		Assume $\alpha A^2=0$. Let $w_1,\ldots,w_r$ be a basis of $W$
		such that
		\[
		A^2x=\sum_{i=1}^r c_i\sigma(w_i,x)w_i,\qquad c_i\ne0.
		\]
		Suppose that one can choose $p_1,\ldots,p_r\in \base$ satisfying
		\begin{equation}\label{lifts}
			\sigma(p_i,Ax)=\sigma(w_i,x)\quad(x\in \base),\qquad
			\sigma(p_i,p_j)=0\quad(1\leq i,j\leq r).
		\end{equation}
		Then the standard realization admits a complete invariant flat
		symplectic connection. Conversely, if an infinitesimally symplectic
		$H$ satisfies $H^2=0$ and $HA=\tfrac32 A^2$, such lifts exist.
	\end{theorem}
	\begin{proof}
		We obtain the required basis by diagonalizing the symmetric bilinear form
		$\sigma(A^2x,y)$ on $\base/\ker A^2$, whose dual is identified with $W$
		by $\sigma$. Each individual lift exists since $\ker A\subseteq W^\perp$.
		All lifts are orthogonal to $W$ because
		$\sigma(p_i,A^2x)=\sigma(w_i,Ax)=0$. Under \eqref{lifts} the
		span of the $w_i,p_i$ is therefore isotropic. Put
		\[
		\begin{aligned}
			Hx&=\tfrac32\sum_i c_i
			\big(\sigma(p_i,x)w_i+\sigma(w_i,x)p_i\big),\\
			v&=v_0+\sum_i c_i\sigma(v_0,p_i)p_i,
			\quad \sigma(v_0,\cdot)=-\alpha .
		\end{aligned}
		\]
		The displayed formula gives $H^\dagger=-H$, $H^2=0$ and
		$HA=\tfrac32 A^2$. Also $\sigma(v,W)=0$,
		$\sigma(v,p_i)=\sigma(v_0,p_i)$ and
		\[
		2\sigma(v,Hx)=3\sum_i c_i\sigma(v_0,p_i)\sigma(w_i,x)
		=3\sigma(v,Ax)+3\alpha(Ax).
		\]
		Proposition~\ref{prop:ansatz} and Theorem~\ref{glo}
		give flatness and completeness.
		Conversely, choose $z_i$ with $\sigma(z_i,w_j)=2\delta_{ij}/(3c_i)$.
		Then $p_i=-Hz_i$ satisfy \eqref{lifts}, since
		$\sigma(-Hz_i,Ax)=\sigma(z_i,HAx)$ and $H^2=0$.
	\end{proof}
	
	In rank one the condition on the lifts reduces to $\sigma(p,p)=0$. This settles
	the case $\alpha A^2=0$. Allowing a nonzero product on the reduction
	also covers $\alpha A^2\ne0$.
	
	\begin{theorem}\label{r1}
		If $\operatorname{rank} A^2=1$, the standard realization admits
		a complete invariant flat torsion-free symplectic connection for
		every $\alpha\in \base^*$.
	\end{theorem}
	\begin{proof}
		Write $A^2x=c\,\sigma(w,x)w$ with $W=\R w$ and $c\ne0$.
		This is possible since $\ker A^2=W^\perp$. Choose $z$ such that
		$A^2z=-w$ and put $p=A^\dagger z$. Then
		\[
		\sigma(z,w)=1/c,\qquad \sigma(p,Ax)=\sigma(z,A^2x)=\sigma(w,x),
		\qquad \sigma(p,w)=0.
		\]
		The last equality follows by replacing $x$ by $Ax$.
		If $\alpha(w)=0$, Theorem~\ref{thm:lift7} applies with this
		single lift $p$.
		
		Suppose $a=\alpha(w)\ne0$. Choose $v_0\in\base$ such that $\sigma(v_0,\cdot)=-\alpha$.
		In \eqref{flN} take $b=0$ and set
		\begin{align*}
			Hx&=-3c\big(\sigma(p,x)w+\sigma(w,x)p\big),\\
			v_*&=v_0+\tfrac{2ca}{3}z,\qquad v=v_*-2c\,\sigma(v_*,p)p,\\
			M_xy&=\frac{9c}{\sigma(w,v)}\sigma(w,x)\sigma(w,y)w.
		\end{align*}
		Since $\sigma(p,w)=0$ and $\sigma(z,w)=1/c$,
		\[
		\sigma(v,w)=\sigma(v_*,w)=-a+\tfrac{2ca}{3}\sigma(z,w)
		=-\tfrac a3,\qquad \sigma(w,v)=\tfrac a3\ne0.
		\]
		Both $H$ and $M_x$ are skew-adjoint by symmetry of their pairings
		with $\sigma$. The isotropic plane spanned by $w$ and $p$ contains the image of $H$ and lies in its kernel. Hence $H^2=0$.
		Since $A^3=0$ and $\ker A^2=W^\perp$, we have
		$\sigma(w,Ax)=0$. Thus $HAx=-3c\,\sigma(p,Ax)w=-3A^2x$.
		Together with $M_w=0$ and $Hw=0$, the pairing computed above gives
		\eqref{fleq}.
		
		Both $H$ and $A$ have image in $W^\perp$. Each $M_x$ has image in
		$W$ and kills $W^\perp$, so $M_xKy=M_xM_y=M_xH=0$.
		Furthermore $HM_x=0$ and $M_{Ax}=0$. Passing to adjoints in
		$HA=-3A^2$ and using $(A^2)^\dagger=-A^2$ yields
		$A^\dagger H=HA$. Consequently
		\[
		K^\dagger K=(-H-A^\dagger)(H-A)
		=-H^2+HA-A^\dagger H+A^\dagger A=A^\dagger A .
		\]
		This proves \eqref{fl1}. The key identity in \eqref{fl2} is
		\[
		M_xv=9A^2x=(H^2-2HA+3A^2)x.
		\]
		Finally $\sigma(v,p)=\sigma(v_*,p)$ and
		\[
		\sigma(v,Ax)=-\alpha(Ax)+\tfrac{2ca}{3}\sigma(p,x)
		-2c\,\sigma(v,p)\sigma(w,x).
		\]
		On the other hand,
		\[
		\begin{aligned}
			\tfrac23\sigma(v,Hx)&
			=-2c\big(\sigma(p,x)\sigma(v,w)+\sigma(w,x)\sigma(v,p)\big)\\
			&=\tfrac{2ca}{3}\sigma(p,x)-2c\,\sigma(w,x)\sigma(v,p).
		\end{aligned}
		\]
		Subtracting proves \eqref{fl3}. Completeness follows from Theorem~\ref{glo}.
	\end{proof}
	
	\begin{example}\label{rK1}
		Fix a basis $b_1,\ldots,b_6$ of $\base$ and let
		\[
		\sigma=b^{13}+b^{25}+b^{46},\qquad
		Ab_1=b_2,\quad Ab_2=b_3,\quad Ab_4=b_5,\qquad \alpha=b^2,
		\]
		where $b^{ij}=b^i\wedge b^j$ and the other images are zero.
		Then $A^2x=b^1(x)b_3$, so $A^2$ is infinitesimally symplectic of
		rank one, $A^3=0$ and $\alpha A^2=0$. Since
		$\sigma(Ab_1,Ab_4)=1$, we have $J(e,b_1,b_4)=2f$.
		The resulting eight-dimensional algebra is non-Lie.
		For $\alpha=b^2$ take $w=b_3$, $c=-1$, $p=b_5$ and $v=b_5$
		in the construction of Theorem~\ref{thm:lift7}. For $\alpha=b^3$
		take $z=-b_1$ in Theorem~\ref{r1}. The data are
		\[
		Hb_1=-3b_5,\quad Hb_2=-3b_3,\quad v=-\tfrac13 b_1,\quad
		M_{b_1}b_1=-27b_3,\quad b=0,
		\]
		with all other basic values of $H,M$ zero. By \eqref{class4}
		the first algebra has class three and the second class four.
		Thus they are nonisomorphic even as abstract Malcev algebras.
	\end{example}
	
	\begin{remark}
		Dimension eight is minimal among non-Lie double extensions of
		abelian symplectic algebras with $\operatorname{rank}A^2=1$.
		Indeed, $A^3=0$ forces one Jordan block of size three. In dimension
		four the only remaining block has size one. Then $A(\base)$ is a plane
		containing $A^2(\base)$ and orthogonal to that line, so it is isotropic.
		Corollary~\ref{cor:abelianbase} would make the extension Lie.
	\end{remark}
	
	In higher rank the lifts in Theorem~\ref{thm:lift7} need not be
	mutually orthogonal. When $\alpha A^2=0$, we can always arrange
	orthogonality by adjoining an abelian symplectic summand.
	
	\begin{corollary}
		For any non-Lie extension in this section with $\alpha A^2=0$,
		there exists an abelian symplectic algebra $\mathfrak a$ of dimension at most
		$2\lfloor r/2\rfloor$, $r=\operatorname{rank}A^2$, such that
		the standard realization of $\m\orthsum \mathfrak a$ admits a complete
		invariant flat symplectic connection.
	\end{corollary}
	\begin{proof}
		Choose any individual lifts $p_i$ and let $\Gamma_{ij}=\sigma(p_i,p_j)$.
		Take $\mathfrak a=\R^r/\ker \Gamma$ with the form induced by $-\Gamma$, and let $u_i$
		denote the images of the coordinate vectors. Extend $A$ and $\alpha$
		by zero on $\mathfrak a$. The resulting extension is precisely $\m\orthsum \mathfrak a$
		and the new lifts $p_i+u_i$ are pairwise orthogonal. Apply
		Theorem~\ref{thm:lift7} and use the even rank of $\Gamma$.
	\end{proof}
	
	\begin{example}\label{ex:ranktwo}
		The extra orthogonality condition is substantive. Let $\base$ have basis
		$u_1,u_2,t_1,t_2,w_1,w_2$ with nonzero pairings
		$\sigma(w_i,u_j)=\delta_{ij}$ and $\sigma(t_1,t_2)=1$ up to
		skew-symmetry. Set $Au_i=t_i$, $At_i=\tfrac23 w_i$, $Aw_i=0$ and $\alpha=0$.
		Here $A^2x=\tfrac23\sum_i\sigma(w_i,x)w_i$ and $A(\base)$ is not isotropic.
		Each lift belongs to $W^\perp$ and the two lifts project to a basis
		of the symplectic plane $W^\perp/W$, dual to the classes of $t_1,t_2$
		under its form. Hence they cannot be orthogonal. Thus a square-zero $H$ with $M=0$ cannot work.
		
		Nevertheless the original space has a complete invariant flat
		symplectic connection. In the ordered blocks $(u,t,w)$ of size two,
		put
		\[
		J_0=\begin{pmatrix}0&1\\-1&0\end{pmatrix},\quad R=I_2+J_0,\qquad
		H=\begin{pmatrix}0&0&0\\R&0&0\\0&R^{\mathsf T}J_0&0\end{pmatrix}.
		\]
		This $H$ is infinitesimally symplectic. The only nonzero blocks of
		$H^2$ and $HA$ are the lower left blocks, equal to $2J_0$ and
		$I_2+J_0$, respectively. Thus $H^2-2HA+3A^2=0$. Taking adjoints
		and adding yields $H^2=HA-A^\dagger H$, which is equivalent to the
		last equation in \eqref{fl1}. With $M=v=b=0$ all other
		conditions hold. Completeness follows from
		Theorem~\ref{glo}. In particular,
		the assumption $H^2=0$ would exclude genuine solutions.
	\end{example}
	
	Table~\ref{tab:models} compares the constructions. In each row the
	standard realization carries a complete invariant flat torsion-free
	symplectic connection. Only the six-dimensional rows constitute a
	classification.
	\begin{table}[htbp]
		\centering\small
		\caption{Non-Lie extensions with abelian base. The class is the
			nilpotency class of the tangent algebra.}\label{tab:models}
		\begin{tabular}{@{}ccccc l@{}}
			\hline
			Dimension & Data & $\operatorname{rank}A^2$ & Class & $M$ & Construction\\
			\hline
			$6$ & $\varepsilon=+1$ & 0 & 3 & $0$ & Theorem~\ref{flt}\\
			$6$ & $\varepsilon=-1$ & 0 & 3 & $0$ & Theorem~\ref{flt}\\
			$8$ & $\alpha=b^2$ & 1 & 3 & $0$ & Example~\ref{rK1}\\
			$8$ & $\alpha=b^3$ & 1 & 4 & $\ne0$ & Example~\ref{rK1}\\
			$8$ & $\alpha=0$ & 2 & 3 & $0$ & Example~\ref{ex:ranktwo}\\
			\hline
		\end{tabular}
	\end{table}
	
	\section{Invariant cohomology, exactness and finite volume}\label{Sglb}
	
	We now return to the standard realization. The reduction theory
	provides an invariant foliation, while the center of the tangent
	algebra gives an obstruction to a coadjoint orbit description.
	Passing to a central extension resolves this obstruction and leads
	to a question about the primitives of the orbit form.
	
	\begin{corollary}
		Every standard realization admits an invariant Lagrangian foliation.
		If the tangent algebra has nonzero center, the standard action has
		no equivariant moment map.
	\end{corollary}
	\begin{proof}
		Let $\mathfrak l$ be the Lagrangian subalgebra in
		Theorem~\ref{thgen}. It is stable under the connected
		group $H_D$. The corresponding distribution pulls back to the
		left-invariant distribution on $G_D$ defined by the Lie subalgebra
		$\h_D\oplus\mathfrak l$, and hence is integrable. For the second assertion, any $z\in Z(\m)$ is
		central in $\G_D$ by \eqref{D} and \eqref{env}. An equivariant
		moment map would express $\widetilde\omega$ of
		Proposition~\ref{prc}, up to sign, as a functional applied
		to the Lie bracket. This would give
		$\omega(z,x)=0$ for every $x\in\m$, a contradiction for $z\ne0$.
	\end{proof}
	
	For a nonzero nilpotent tangent algebra the center is nonzero.
	Passing to a central extension removes the preceding obstruction.
	Beckett and Figueroa-O'Farrill~\cite{BF} obtain a covering of a
	coadjoint orbit. In the nilpotent case considered below, the covering has a single sheet, and the
	extension is specified by the original form.
	
	\begin{pro}
		If $\m$ is nilpotent, then $\G_D$ is nilpotent and $G_D/H_D$ is
		equivariantly symplectomorphic to a coadjoint orbit of the simply
		connected group with Lie algebra
		\[
		\widehat{\G}=\G_D\oplus\R z,\qquad
		[X,Y]_{\widehat{\G}}=[X,Y]_{\G_D}+\widetilde\omega(X,Y)z,
		\qquad [z,\widehat{\G}]=0 .
		\]
		The action on $G_D/H_D$ is through the projection onto $G_D$.
	\end{pro}
	\begin{proof}
		Fix $x\in\m$. In $\G_D$ one has
		$[x,y]_{\G_D}=L_xy+D(x,y)$ and
		$[x,D(x,y)]_{\G_D}=2L_x^2y$ by \eqref{D}. By induction,
		$(\ad_{\G_D}x)^j y$ lies in the span of $L_x^j y$ and
		$D(x,L_x^{j-1}y)$ for $j\geq1$. Thus $\ad_{\G_D}x$ acts nilpotently
		on $\G_D$, since it maps $\h_D$ into $\m$ and $L_x$ is nilpotent.
		By Theorem~\ref{thm:global} the complexified adjoint representation
		is triangularizable. Its generators $\ad_{\G_D}x$, $x\in\m$, are
		strictly upper triangular in this common basis. As $\m$ generates
		$\G_D$, Engel's theorem gives nilpotence of $\G_D$.
		
		The extension is a Lie algebra by Proposition~\ref{prc}
		and is again nilpotent. Let $\xi$ vanish on $\G_D$ and satisfy
		$\xi(z)=1$. Its stabilizer algebra is $\h_D\oplus\R z$.
		The stabilizer group is connected. Indeed, the exponential map is
		bijective and, for a nilpotent operator $N$, one has
		$\ker(\exp N-\Id)=\ker N$. Apply this to the infinitesimal
		coadjoint action. The integrated projection intertwines the two exponential
		diffeomorphisms. Hence the inverse image of $H_D=\exp(\h_D)$
		is $\exp(\h_D\oplus\R z)$, exactly the stabilizer. The orbit map induces a
		diffeomorphism, and the orbit form at $\xi$ pairs the tangent
		vectors generated by $X,Y$ as
		$\xi([X,Y]_{\widehat{\G}})=\widetilde\omega(X,Y)$, with this
		choice of sign for the orbit form. This proves the assertion.
	\end{proof}
	
	Does the orbit form admit an invariant primitive? Even at the
	origin, this question requires some care.
	Call an alternating form on $\m$ \emph{algebraically exact} if
	$\omega(x,y)=-\xi([x,y])$ for some $\xi\in\m^*$. In a Malcev
	algebra such a form need not be closed. If it is closed, then
	$\xi(J(x,y,z))=0$. Since $\mathcal J(\m)$ is an ideal, this implies
	$\mathcal J(\m)\subseteq\ker\omega$. Hence a nondegenerate closed
	algebraically exact form forces $\m$ to be Lie. Among Lie algebras
	with a given Frobenius form, homogeneity is equivalent to
	metabelianity by Corollary~\ref{cor:lie} and the formula for $\omega$.
	
	On $G/H$, an invariant primitive requires in addition that $\xi$
	be fixed by $H$~\cite[Theorem~5.1]{ABDM}. The distinction already
	appears in Example~\ref{ex:flag}, whose form is algebraically exact. We write
	$\Omega^\bullet(G/H)^G$ for the complex of invariant forms and
	$Z^k_{\rm inv},B^k_{\rm inv}$ for its cocycles and coboundaries.
	Thus $B^2_{\rm inv}$ consists of differentials of invariant one-forms.
	In the terminology of~\cite{ABDM}, a homogeneous space is
	\emph{Frobeniusian} if $B^2_{\rm inv}$ contains a symplectic form.
	
	\begin{theorem}\label{thm:primitive}
		On any reductive homogeneous space of Malcev type, every invariant
		one-form $\Theta$ satisfies
		\begin{equation}\label{primbound}
			\Theta_o(\m^3)=0,\qquad \m^2\subseteq\ker(d\Theta)_o,\qquad
			\operatorname{rank}(d\Theta)_o\leq\dim\m-\dim\m^2.
		\end{equation}
		In positive dimension the space is never Frobeniusian. On the
		standard realization $X_D=G_D/H_D$ one has natural identifications
		\begin{align}
			\Omega^1(X_D)^{G_D}&\simeq(\m/\m^3)^*,&
			Z^1_{\rm inv}&\simeq(\m/\m^2)^*,&
			B^2_{\rm inv}&\simeq(\m^2/\m^3)^*.\label{invspaces}
		\end{align}
	\end{theorem}
	\begin{proof}
		Write $\xi=\Theta_o$. Infinitesimal invariance implies that $\xi$
		annihilates $\rho(\h)\m$, which contains $\h_D\m=\m^3$ by
		\eqref{type} and \eqref{thirdpower}. Now
		$(d\Theta)_o(x,y)=-\xi([x,y])$ gives \eqref{primbound}.
		Nondegeneracy would force $\m^2=0$ and hence $d\Theta=0$.
		
		For $X_D$, connectedness of $H_D$ makes annihilation of $\m^3$
		sufficient for invariance. Closedness means annihilation of $\m^2$.
		Restriction to $\m^2/\m^3$ maps $(\m/\m^3)^*$ onto
		$(\m^2/\m^3)^*$ with kernel $(\m/\m^2)^*$, proving the last
		identification.
	\end{proof}
	
	In particular, write $W_0=\bigcap_{x,y\in\m}\ker R^{0,1}(x,y)$.
	By Proposition~\ref{prop:parallel6}, the isomorphism
	$v\mapsto\omega(v,\cdot)$ sends $W_0=(\m^3)^\perp$ onto the
	annihilator of $\m^3$ in $\m^*$. By \eqref{invspaces}, these are
	exactly the values at $o$ of the $G_D$-invariant one-forms on $X_D$.
	
	For nilpotent $G_D$ the non-existence assertion also follows from~\cite[Theorem~1.3]{ABDM}. The bound \eqref{primbound} applies even
	when the transitive group is non-unimodular. For example, take the
	orthogonal direct sum of Example~\ref{ex:six} with the symplectic
	Lie algebra $[e_7,e_8]=e_8$, $\omega(e_7,e_8)=1$. The second summand
	has isotropic derived algebra and mixed inner derivations vanish.
	Here $\operatorname{tr}(\ad_{\G_D}e_7)=\operatorname{tr}L_{e_7}=1$,
	since $[e_7,\h_D]\subseteq\m$. Thus the unimodularity obstruction
	of~\cite[Proposition~5.2]{ABDM} does not apply.
	
	\begin{corollary}
		For every nonzero homogeneous symplectic Malcev algebra the standard
		realization is contractible. Its symplectic form $\Omega$ is exact
		and represents a nonzero class in $H^2(\G_D,\h_D)$.
	\end{corollary}
	\begin{proof}
		Both $G_D$ and $H_D$ are simply connected solvable Lie groups
		by the proof of Theorem~\ref{thm:global}. Each is diffeomorphic to
		a Euclidean space. Indeed, in positive dimension a nonzero Lie
		algebra character integrates to a surjection onto $\R$. A
		one-parameter section identifies the group, as a manifold, with
		the product of $\R$ and the kernel. The kernel is connected and
		simply connected, so induction applies. The
		homotopy sequence of $H_D\to G_D\to X_D$ gives vanishing of all
		homotopy groups of $X_D$. Since a manifold has the homotopy type
		of a CW complex, $X_D$ is contractible. Consequently
		$H^2_{\rm dR}(X_D)=0$. Evaluation at the origin identifies the
		invariant complex with the relative Lie algebra complex because
		$H_D$ is connected. Theorem~\ref{thm:primitive} gives the nonvanishing
		of the relative class. In particular the comparison map
		$H^2(\G_D,\h_D)\to H^2_{\rm dR}(X_D)$ is not injective.
	\end{proof}
	
	\begin{example}
		For the two models \eqref{sixlist} we have
		$\m^3=\R e_6$ and $\m^2=\spn\{e_4,e_5,e_6\}$. Thus
		\eqref{invspaces} gives $\dim\Omega^1(X_D)^{G_D}=5$,
		$\dim Z^1_{\rm inv}=3$ and
		$B^2_{\rm inv}=\spn\{e^{12},e^{13}\}$. To compute $Z^2_{\rm inv}$,
		write $\eta_{ij}=\eta(e_i,e_j)$. The isotropy is generated by
		$D(e_2,e_3)=-2\varepsilon e^1\otimes e_6$, so invariance is
		equivalent to $\eta_{i6}=0$ for $2\le i\le5$. Closure on the triples
		$(1,2,3)$, $(1,2,5)$ and $(1,3,4)$ leaves just
		$\eta_{25}=\varepsilon\eta_{34}$ and $\eta_{16}=\eta_{45}$.
		All other triples give zero. Hence the invariant closed forms are
		\[
		\begin{aligned}
			\eta={}&a(e^{16}+e^{45})+b e^{12}+c e^{13}+d e^{14}+p e^{15}\\
			&+q e^{23}+r e^{24}+s(e^{34}+\varepsilon e^{25})+t e^{35}.
		\end{aligned}
		\]
		Expansion along the last row gives
		$\det(\eta_{ij})=a^2(aq-rt+\varepsilon s^2)^2$. In particular,
		\[
		\dim H^2(\G_D,\h_D)=9-2=7,\qquad H^2_{\rm dR}(X_D)=0.
		\]
		Passing to relative cohomology removes exactly $b,c$. Thus every
		invariant representative of a class with $a(aq-rt+\varepsilon s^2)\ne0$
		is symplectic.
	\end{example}
	
	For compact homogeneous symplectic manifolds, Borel's theorem for
	compact semisimple actions and the splitting theorem of Zwart and
	Boothby distinguish a compact semisimple part from a torus factor~\cite[Theorems~5.8 and~5.11 and Corollary~6.10]{ZB}. See also~\cite[Appendix~A]{BGZ}. In our setting the transitive solvable ideal
	already excludes the semisimple part. We give a direct argument
	under the weaker assumption of finite symplectic volume. It also
	determines the product of the chosen reductive complement.
	
	\begin{theorem}\label{fini}
		Let $G$ be a connected Lie group, $H$ a closed subgroup, and
		$(G/H,\Omega)$ a symplectic reductive homogeneous space of Malcev
		type for the chosen complement $\m$. If the measure defined by
		$\Omega^n/n!$, $2n=\dim(G/H)$, has finite total mass, then
		$[\m,\m]_{\G}=0$ and $G/H$ is a torus with a translation-invariant
		symplectic form. In particular,
		every global realization with non-Lie tangent product has infinite
		symplectic volume.
	\end{theorem}
	\begin{proof}
		Let $p:\G\to\m\subseteq\G$ be projection along $\h$ and put
		$\eta(X,Y)=\omega(pX,pY)$. Both tensors are fixed by
		$\operatorname{Ad}(H)$, and $\eta$ is a Lie algebra cocycle since it
		is the value of the pullback of $\Omega$ at the identity. We first
		claim that whenever $\ad_{\G}N$ is nilpotent,
		\begin{equation}\label{recur}
			[\ad_{\G}N,p]=0,\qquad \eta(N,[\G,\G]_{\G})=0.
		\end{equation}
		Fix one such $N$. Let $F(gH)=g\cdot(p,\eta)$ for the tensor action
		induced by $\operatorname{Ad}$. The $H$-invariance above makes $F$
		well defined. The transformation $T(q)=\exp(N)q$ preserves the
		finite symplectic measure. For each member $U$ of a countable basis
		of $G/H$, Poincar\'e recurrence gives infinitely many returns to $U$
		for almost every point of $U$. Removing the union of the exceptional
		null sets, we obtain for each remaining $q$ a sequence $k_j\to\infty$
		with $T^{k_j}q\to q$, by choosing successively smaller neighbourhoods.
		
		Write $B=\ad_{\G}N$. For $F(q)=(p_q,\eta_q)$ the components of
		$F(\exp(tN)q)$ are
		\[
		e^{tB}p_qe^{-tB},\qquad
		(X,Y)\longmapsto\eta_q(e^{-tB}X,e^{-tB}Y).
		\]
		Both are polynomial in $t$ since $B$ is nilpotent. For each
		recurrent $q$ their values at $k_j$ tend to their values at zero,
		so each coordinate polynomial is constant. These points are dense
		because the symplectic measure has full support. For each fixed
		$t$, continuity therefore gives $F(\exp(tN)o)=F(o)$.
		Differentiation gives $[B,p]=0$ and
		$\eta([N,X],Y)+\eta(X,[N,Y])=0$ for all $X,Y\in\G$.
		By the cocycle identity the left side equals $\eta(N,[X,Y])$.
		This proves \eqref{recur} for each $N$ separately.
		
		Set $N=[x,y]_{\G}$ with $x,y\in\m$, and recall the ideal
		$\mathfrak t=\spn\{[u,v]_{\h}:u,v\in\m\}\oplus\m$ from
		Theorem~\ref{thm:global}. Since $\mathfrak t$ is solvable,
		Lie's theorem applied to its adjoint action on $\G_\C$ shows that
		$\ad_{\G}N$ is nilpotent. The second identity in \eqref{recur}
		now gives $\omega([x,y],[z,t])=0$ for all $x,y,z,t\in\m$.
		By Corollary~\ref{cor:lie} the tangent product is Lie. The first
		identity gives $[N,\m]_{\G}\subseteq\m$. Taking the $\h$-component
		yields $[[x,y],z]_{\h}=0$, where the inner bracket is the tangent
		product. Applying $\rho$ gives
		\[
		0=D([x,y],z)=2L_{[[x,y],z]}.
		\]
		Hence $\m^3$ is central and $\m^4=0$.
		
		It follows that $\G_D$ is nilpotent. Indeed, for this Lie product
		$\h_D=\ad_{\m}(\m')$ is abelian and maps $\m$ into $\m^3$.
		Thus $[\G_D,\G_D]\subseteq\h_D+\m'$ and
		$[\G_D,\h_D+\m']\subseteq\m^3$, which is central in $\G_D$.
		The central extension $\mathfrak t$ is therefore nilpotent.
		For every $N\in\mathfrak t$, the operator $\ad_{\G}N$ maps $\G$
		into $\mathfrak t$ and acts nilpotently there. Applying
		\eqref{recur} again, now to all $N\in\m$, gives
		$\omega(\m,\m')=0$ and $[\m,\m]_{\G}\subseteq\m$.
		Nondegeneracy proves $[\m,\m]_{\G}=0$.
		
		Since $[\h,\m]\subseteq\m$, the abelian subspace $\m$ is now an
		ideal of $\G$. Its exponential image is normal in the connected
		group $G$ and has an open orbit through $o$, hence acts transitively.
		The additive group $\m$ acts through this image with discrete
		stabilizer $\Gamma$, since the differential of the orbit map at
		zero is an isomorphism. Its invariant volume on
		$\m/\Gamma$ is finite only if $\Gamma$ is a full lattice. This gives
		the stated symplectic torus.
	\end{proof}
	
	\begin{remark}
		In positive dimension the contractible standard realization
		cannot be a torus, so its symplectic volume is infinite.
		The finite-volume conclusion concerns the specified transitive
		action and invariant form. A compact quotient by a discrete group of symplectomorphisms
		need not carry the original transitive action.
	\end{remark}
	

\begingroup
	\small
	\begin{thebibliography}{99}
		\setlength{\itemsep}{6pt}
		\setlength{\parsep}{0pt}
		\interlinepenalty=10000
		\raggedright
		
		\bibitem{ABDM} A. Abouqateb, M. Boucetta, O. Dani and M. W. Mansouri,
		\emph{On exact symplectic homogeneous spaces with invariant primitive},
		J. Geom. Phys. \textbf{229} (2026), 105935,
		\href{https://doi.org/10.1016/j.geomphys.2026.105935}{doi:10.1016/j.geomphys.2026.105935}.
		
		\bibitem{AD} A. Abouqateb and O. Dani, \emph{Some invariant connections on symplectic reductive homogeneous spaces}, preprint (2025), \href{https://arxiv.org/abs/2506.23211v1}{arXiv:2506.23211v1}.
		
		\bibitem{AB} H. Albuquerque and S. Benayadi, \emph{Quadratic Malcev superalgebras}, J. Pure Appl. Algebra \textbf{187} (2004), 19--45, \href{https://doi.org/10.1016/S0022-4049(03)00145-2}{doi:10.1016/S0022-4049(03)00145-2}.
		
		\bibitem{BC} O. Baues and V. Cort\'es, \emph{Symplectic Lie groups I--III}, preprint (2013), \href{https://arxiv.org/abs/1307.1629}{arXiv:1307.1629}.
		
		\bibitem{BGZ} O. Baues, W. Globke and A. Zeghib, \emph{Rigidity of pseudo-Hermitian homogeneous spaces of finite volume}, preprint (2020), \href{https://arxiv.org/abs/2006.05780}{arXiv:2006.05780}.
		
		\bibitem{BF} A. Beckett and J. Figueroa-O'Farrill, \emph{Symplectic actions and central extensions}, preprint (2022), \href{https://arxiv.org/abs/2203.07405}{arXiv:2203.07405}.
		
		\bibitem{BM} H. Bernstein and D. Witte Morris, \emph{Foliation-preserving maps between solvmanifolds}, Geom. Dedicata \textbf{102} (2003), 91--107.
		
		\bibitem{Carlsson} R. Carlsson, \emph{Malcev-Moduln},
		J. Reine Angew. Math. \textbf{281} (1976), 199--210.
		
		\bibitem{Chu} B. Y. Chu, \emph{Symplectic homogeneous spaces}, Trans. Amer. Math. Soc. \textbf{197} (1974), 145--159, \href{https://doi.org/10.1090/S0002-9947-1974-0342642-7}{doi:10.1090/S0002-9947-1974-0342642-7}.
		
		\bibitem{Davenport} W. H. Davenport, \emph{On inner derivations of Malcev algebras}, Rocky Mountain J. Math. \textbf{2} (1972), no.~4, 565--568, \href{https://doi.org/10.1216/RMJ-1972-2-4-565}{doi:10.1216/RMJ-1972-2-4-565}.
		
		\bibitem{ES} A. Elduque and I. P. Shestakov,
		\emph{Irreducible non-Lie modules for Malcev superalgebras},
		J. Algebra \textbf{173} (1995), no.~3, 622--637.
		
		\bibitem{Hochschild} G. Hochschild, \emph{The Structure of Lie Groups}, Holden-Day, San Francisco, 1965.
		
		\bibitem{KKP} I. Kaygorodov, M. Khrypchenko and P. P\'aez-Guill\'an, \emph{The geometric classification of non-associative algebras: a survey}, Commun. Math. \textbf{32} (2024), no.~2, 185--284, \href{https://doi.org/10.46298/cm.14458}{doi:10.46298/cm.14458}.
		
		\bibitem{KPV} I. Kaygorodov, Y. Popov and Y. Volkov,
		\emph{Degenerations of binary Lie and nilpotent Malcev algebras},
		Comm. Algebra \textbf{46} (2018), 4928--4940,
		\href{https://doi.org/10.1080/00927872.2018.1459647}{doi:10.1080/00927872.2018.1459647}.
		Preprint version, \href{https://arxiv.org/abs/1609.07392}{arXiv:1609.07392}.
		
		\bibitem{K70} E. N. Kuzmin, \emph{Malcev algebras of dimension five over a field of characteristic zero} (Russian), Algebra i Logika \textbf{9} (1970), no.~5, \href{https://www.mathnet.ru/eng/al1275}{691--700}.
		
		\bibitem{Kuzmin} E. N. Kuzmin, \emph{Structure and representations of finite dimensional Malcev algebras}, Quasigroups Related Systems \textbf{22} (2014), no.~1, \href{https://www.math.md/files/qrs/y22-n1/v22-n1-(pp97-132).pdf}{97--132}.
		
		\bibitem{KS} E. N. Kuzmin and I. P. Shestakov, \emph{Non-associative structures}, in \emph{Algebra VI}, Encyclopaedia of Mathematical Sciences, vol.~57, Springer, Berlin, 1995.
		
		\bibitem{Lopez} V. L\'opez Sol\'is, \emph{On a problem by Nathan Jacobson for Malcev algebras}, Linear Algebra Appl. \textbf{736} (2026), 84--125, \href{https://doi.org/10.1016/j.laa.2026.01.028}{doi:10.1016/j.laa.2026.01.028}. Preprint version, \href{https://arxiv.org/abs/2106.01155v5}{arXiv:2106.01155v5}.
		
		\bibitem{Nagy} P. T. Nagy, \emph{Moufang loops and Malcev algebras}, Seminar Sophus Lie \textbf{3} (1992), 65--68.
		
		\bibitem{RZ} S. Ren and R. Zhang, \emph{Skew-symmetric solutions of the classical Yang--Baxter equation and $O$-operators of Malcev algebras}, Filomat \textbf{38} (2024), no.~14, 5003--5019, \href{https://doi.org/10.2298/FIL2414003R}{doi:10.2298/FIL2414003R}.
		
		\bibitem{Sagle} A. A. Sagle, \emph{Malcev algebras}, Trans. Amer. Math. Soc. \textbf{101} (1961), 426--458.
		
		\bibitem{ZB} Ph. B. Zwart and W. M. Boothby, \emph{On compact homogeneous symplectic manifolds}, Ann. Inst. Fourier (Grenoble) \textbf{30} (1980), no.~1, 129--157, \href{https://doi.org/10.5802/aif.778}{doi:10.5802/aif.778}.
	\end{thebibliography}
	\endgroup
	\end{document}